\documentclass[12pt, reqno]{amsart}

\usepackage{anysize}
\marginsize{2.5cm}{2.5cm}{2.5cm}{2.5cm}
\usepackage{setspace}

\usepackage{amsmath, amsfonts, amssymb, amscd, mathtools}
\usepackage[mathscr]{eucal}

\usepackage{enumerate}
\usepackage{enumitem}
\usepackage{graphicx}
\usepackage[all]{xy}
\usepackage[dvipsnames]{xcolor}
\usepackage{tikz-cd}
\usepackage[english]{babel}
\usepackage[utf8]{inputenc}
\usepackage[normalem]{ulem}
\usepackage{comment}
\usepackage{setspace}
\usepackage{array}
\usepackage{booktabs}
\usepackage{float}

\usetikzlibrary{arrows.meta}
\usetikzlibrary{arrows.meta,decorations.markings}

\usepackage[
colorlinks=true,
citecolor=teal,
urlcolor=blue,
linkcolor=blue,
bookmarksopen=true
]{hyperref}

\usepackage{enumerate}
\usepackage[mathscr]{eucal}
\newtheorem{theorem}{Theorem}[section]
\newtheorem{proposition}[theorem]{Proposition}
\newtheorem{lemma}[theorem]{Lemma}
\newtheorem{remark}[theorem]{Remark}
\newtheorem{definition}[theorem]{Definition}
\newtheorem{example}[theorem]{Example}
\newtheorem{corollary}[theorem]{Corollary}
\newtheorem{notation}[theorem]{Notation}

\newcommand{\lr}{\longrightarrow}

\newcommand{\im}{\mathrm{Im}}

\newcommand{\sq}{\mathrm{Sq}^2}

\newcommand{\odd}{\mathrm{odd}}

\newcommand{\ev}{\mathrm{ev}}

\newcommand{\Hs}[1]{H^*(#1;\sq)}

\begin{document}
 \setstretch{1.33}

\baselineskip=15.5pt
\title{$KO$-theory of associated partial flag bundles}

\author[M. Mandal]{Manas Mandal} 
\address{Indian Institute of Technology Kanpur, Kanpur 208016, India}
\email{manas.imsc@gmail.com}

\author[A. S. Thakur]{Ajay Singh Thakur}
\address{Indian Institute of Technology Kanpur, Kanpur 208016, India}
\email{asthakur@iitk.ac.in}


\begin{abstract}
    We study the $KO$-groups of complex and quaternionic partial flag bundles associated to vector bundles. 
    For $\boldsymbol{\nu}=(n_1, \ldots, n_\ell),$ let $\mathbb CG(\boldsymbol{\nu})$ denote the complex partial flag manifold parametrizing orthogonal decompositions of $\mathbb C^n, n=n_1+\cdots+n_\ell,$ into subspaces of dimensions $n_1, \ldots, n_\ell$. Let $\alpha$ be the number of odd entries in $\boldsymbol{\nu}$ and $B$ be a finite CW complex with only even dimensional cells, whose $\sq$-cohomology concentrated in degrees multiples of $4$.
    We determine the $KO$-groups of the partial flag bundle $\mathbb{C}G(\boldsymbol{\nu})(\omega)$ associated to a complex vector bundle $\omega$ over $B$. In the assumptions, we require $\omega$ to admit a trivial summand of rank $\alpha-1$, and the first Chern class $c_1(\omega)=0$ when $\alpha>1$ and $n$ is even.
    We compute the $KO$-groups of a large class of towers of such bundles. This class contains several families of complex partial flag manifolds, generalized Bott towers, and generalized Milnor manifolds. Further, we determine the $KO$-groups of quaternionic partial flag bundles $\mathbb HG(\boldsymbol{\nu})(\eta)$ associated to  vector bundle $\eta$ of  rank $n$ over $B.$
\end{abstract}

\maketitle
\begin{center}
\end{center}

{\small
\setlength{\parskip}{-3pt}
\tableofcontents
}

\section{Introduction} \label{intro}

The study of $KO$-theory is a classical problem in algebraic topology. Despite its broad interest, explicit computations of $KO$-groups are often difficult, and determining the full $KO$-ring structure is even more challenging.

For a finite sequence of positive integers $\boldsymbol{\boldsymbol{\nu}}=(n_1,\ldots,n_\ell)$, we denote by $\mathbb{C}G(\boldsymbol{\nu})$ the complex partial flag manifold parametrizing orthogonal decompositions of $\mathbb{C}^{n_1+\cdots+n_\ell}$ into $\ell$ many subspaces of dimensions $n_i$.
The development of the computation of $KO$-groups, from complex projective spaces to complex Grassmannians and then to complex partial flag manifolds, is summarized in Table~\ref{tab:KO-development}. Related developments in $KO$-theory can be found in \cite{BB, kishimoto, KKO1, kishimoto-ohsita, SST, yagita, zibrowius, zibrowius15}.
\begin{table}[H]
\centering
\small
\renewcommand{\arraystretch}{1.4}
\begin{tabular}{@{}>{\raggedright\arraybackslash}p{0.05\textwidth}
                  >{\raggedright\arraybackslash}p{0.19\textwidth}
                  >{\raggedright\arraybackslash}p{0.33\textwidth}
                  >{\raggedright\arraybackslash}p{0.37\textwidth}@{}}
\toprule
\textbf{Year} & \textbf{Authors} & \textbf{Spaces} & \textbf{Contributions} \\
\midrule
1967 & Fujii~\cite{fujii}
  & Complex projective spaces $\mathbb{C}P^n=\mathbb CG(1,n)$
  & Initiated the study by computing the $KO$-groups of $\mathbb{C}P^n$. \\
\addlinespace
1969 & Hoggar~\cite{hoggar}
  & Complex Grassmannians $G_k(\mathbb{C}^n)=\mathbb CG(k,n-k)$
  & Determined the free part of the $KO$-groups and made certain observations on the torsion; the computation was not complete. \\
\addlinespace
1991 & Hara--Kono~\cite{hara-kono1}
  & Complex Grassmannians $G_k(\mathbb{C}^n)=\mathbb CG(k,n-k)$
  & Gave a complete computation of the $KO$-groups, including the torsion part left open by Hoggar. \\
\addlinespace
2014 & Kishimoto--Kono--Ohsita~\cite{KKO2}
  & Complex partial flag manifolds $\mathbb CG(\boldsymbol{\nu})=\mathbb CG(n_1,\ldots, n_\ell)$
  & Computed the $KO$-groups of $\mathbb CG(\boldsymbol{\nu})$. \\
\bottomrule
\end{tabular}
\caption{Developments of the computation of $KO$-groups.}
\label{tab:KO-development}
\end{table}

Our work fits naturally into the line of study in Table \ref{tab:KO-development}. We consider various complex partial flag bundles associated to complex vector bundles and compute their $KO$-groups. Given a complex vector bundle $\omega$ of rank $n_1+\cdots+n_\ell$ over a space $X$, equipped with a Hermitian metric, the associated complex partial flag bundle $\mathbb{C}G(\boldsymbol{\nu})(\omega)\to X$ is the fiber bundle whose fiber over $x\in X$ is $\mathbb{C}G(\boldsymbol{\nu})$ for the fiber $\omega_x$, that is, the space of orthogonal decompositions of $\omega_x$ into subspaces of dimensions $n_1,\ldots,n_\ell$.

From the works of Hoggar, Hara, Kono, and Ohshita, one observes that for a CW complex with cells concentrated in even dimensions, the computation of the $KO$-groups reduces to two problems (see Remark~\ref{AHSS collapse implies KO groups}):
\begin{enumerate}
    \item Determining the $\mathrm{Sq}^2$-cohomology groups,
    \item Showing that the the Atiyah-Hirzebruch spectral sequence (AHSS) for $KO$-theory collapses at the $E_3$-page.
\end{enumerate}

Before discussing further details,  let us fix some notations.
Let $\omega$ be a complex vector bundle over a finite CW complex $B$ with cells only in even dimensions, $\mathrm{Sq}^2$-cohomology concentrated in $4i$-degrees. Let $\mathcal N^{\boldsymbol{\nu}}_\odd$ denote the number of odd entries in $\boldsymbol{\nu}.$

First, we begin by computing $\mathrm{Sq}^2$-cohomology of complex partial flag bundles associated  to certain complex vector bundles and prove the following result.

\begin{theorem}[Theorem~\ref{Thm sq cohom of partial flag bundle}]\label{sq main thm intro}
   Let $\omega$ admits a trivial bundle summand of rank  $\mathcal N^{\boldsymbol{\nu}}_\odd-1$ and let $\mathcal N:=\lfloor (\mathcal N^{\boldsymbol{\nu}}_\odd-1)/2\rfloor.$ Assume additionally that $c_1(\omega)=0$ whenever $\mathcal N^{\boldsymbol{\nu}}_\odd>1$ and $n=|\boldsymbol{\nu}|$ is even.  Then,  the $\sq$-cohomology algebra of $\mathbb CG(\boldsymbol{\nu})(\omega)$ 
    \[    H^*(\mathbb CG(\boldsymbol{\nu})(\omega);\sq)\cong
    \begin{cases}
        \Re, & \text{if }\mathcal N^{\boldsymbol{\nu}}_\odd\le 1,\\
        \Re\otimes\Lambda_{\mathbb Z/2} \big(\{\vartheta_i: 1\le i\le \mathcal N\}\big), & \text{if } \mathcal N^{\boldsymbol{\nu}}_\odd> 1,\text{ $n$ is odd,}\\
        \Re\otimes \Lambda_{\mathbb Z/2} \big(\{\vartheta_i: 1\le i\le \mathcal N+1\}\big), & \text{if }\mathcal N^{\boldsymbol{\nu}}_\odd>1,\text{ $n$ is even,}
    \end{cases}
    \]
 where
    \[
    \Re=H^*(B;\sq)[c_{2i,j}^2 :  1\le 2i \le n_i,\; 1\le j \le \ell ]\big/\langle h_{2t}^2 :  1\le 2t\le  n-\mathcal N^{\boldsymbol{\nu}}_\odd\rangle,
    \]
    for $h_{2t}^2= c_{2t}(\omega)^2 + \sum_{i_1+\cdots i_\ell=t} c_{2i_1,1}^2\cdots c_{2i_\ell, \ell}^2$ and 
    $\Lambda_{\mathbb Z/2}(S)$ is the exterior algebra generated by the elements in the set $S$ over $\mathbb Z/2$.
\end{theorem}

Next we proceed to show that the AHSS collapses at $E_3$-page.

\begin{theorem}[Theorem~\ref{AHSS collapse for associated partial flag of w+l}]\label{main thm KO intro}
     Let $\omega$ admit a trivial bundle summand of rank at least $\mathcal N^{\boldsymbol{\nu}}_\odd-1$. 
    Then, the AHSS for $KO$-theory of $\mathbb{C}G(\boldsymbol{\nu})(\omega)$ collapses at the $E_3$-page, provided the assumption that $c_1(\omega)=0$ whenever $\mathcal N^{\boldsymbol{\nu}}_\odd>1$ and $n=|\boldsymbol{\nu}|$ is even.
    Consequently, using Theorem~\ref{sq main thm intro}, the $KO$-groups of $\mathbb CG(\boldsymbol{\nu})(\omega)$ are determined.
\end{theorem}

As an application, we obtain the following theorem which computes the $KO$-theory of various towers of associated complex partial flag bundles, including certain Bott towers and a restricted class of generalized Milnor manifolds.

\begin{theorem}[Theorem~\ref{ko of towers}]\label{ko of towers}
    Let $\mathcal{T}$ be a $t$-stage tower of associated partial flag bundles $\mathcal{T}_i := \mathbb{C}G(\boldsymbol{\nu}_i)(\eta_{i-1})$ for $i=1,\ldots,t$, where $\eta_i$ is a complex vector bundle over $\mathcal{T}_{i}$, $\mathcal{T}_0=B$, and $\mathcal T=\mathcal T_t$. Assume  that the pairs $(\boldsymbol{\nu}_i, \eta_{i-1}), i=1, \ldots, t,$ satisfy $(1)$ or $(2)$.
    \begin{enumerate}
        \item The number $\mathcal{N}^{\boldsymbol{\nu}_i}_{\odd}$ of odd entries in $\boldsymbol{\nu}_i$ is at most $1$.
        \item The bundle $\eta_i$ has odd rank and admits a trivial summand of rank $\mathcal{N}^{\boldsymbol{\nu}_i}_{\odd}-1$.
    \end{enumerate}
    Then the AHSS for $KO^*(\mathcal{T})$ collapses at the $E_3$-page. Consequently,  the $KO$-groups of $\mathcal{T}$ are determined.
\end{theorem}

We also continue the study in the quaternionic setting. 
For a quaternionic vector bundle $\omega$ over the CW complex $B$,
we show that the AHSS for the $KO$-theory of
$\mathbb{H}G(\boldsymbol{\nu})(\omega)$ collapses at the $E_3$-page.
Consequently, the $KO$-groups of $\mathbb{H}G(\boldsymbol{\nu})(\omega)$ are understood.

\vspace{.2in}
The organization of the work is as follows. In Section~\ref{sec:prelim}, we prepare the necessary background, including the cohomology of partial flag manifolds and some observations on regular sequences. Using these, in Section~\ref{sec:Sq2} we compute the $Sq^2$-cohomology of a large class of associated complex and quaternionic partial flag bundles. Section~\ref{sec:KO} is devoted to showing that the Atiyah--Hirzebruch spectral sequence for $KO$-theory collapses for such bundles. This determines the $KO$-groups of these bundles, and in turn those of a class of towers of associated partial flag bundles.

\section{Preliminaries}\label{sec:prelim}
In this section, we recall some preliminaries.

\subsection{Complex partial flag manifolds}

Let $n \ge 1$ be a positive integer, and let $\boldsymbol{\nu} = (n_1, \dots, n_\ell)$ be a sequence of natural numbers such that $\sum_{j=1}^\ell n_j = n$ with each $n_j \ge 1$. The \emph{complex partial flag manifold} associated with $\boldsymbol{\nu}$, is the homogeneous space
\[
\mathbb{C}G(\boldsymbol{\nu}) := U(n)\big/(U(n_1) \times \cdots \times U(n_\ell)).
\]
Geometrically, $\mathbb{C}G(\boldsymbol{\nu})$ serves as the moduli space of orthogonal decompositions of $\mathbb{C}^n$ into $\ell$ many subspaces of dimensions $n_1, \ldots, n_\ell$. That is, a point in $\mathbb{C}G(\boldsymbol{\nu})$ corresponds to an ordered sequence $(V_1, \dots, V_\ell)$ of mutually orthogonal complex subspaces $V_j \subset \mathbb{C}^n$ satisfying $\dim_{\mathbb{C}} V_j = n_j$ for $1 \le j \le \ell$, and $\bigoplus_{j=1}^\ell V_j = \mathbb{C}^n$. The complex dimension of this smooth compact manifold is
\[
\dim_{\mathbb{C}} \mathbb{C}G(\boldsymbol{\nu}) = \sum_{1 \le i < j \le \ell} n_i n_j.
\]

There are $\ell$ canonical vector bundles $\gamma_1, \dots, \gamma_\ell$ over $\mathbb{C}G(\boldsymbol{\nu})$, where the fiber of $\gamma_j$ over $(V_1, \dots, V_\ell)$ is the vector space $V_j$. By construction, these canonical vector bundles satisfy the Whitney sum isomorphism
\[
\bigoplus_{j=1}^\ell \gamma_j \cong \varepsilon_{\mathbb{C}}^n,
\]
where $\varepsilon_{\mathbb{C}}^n$ denotes the trivial complex bundle of rank $n$ over $\mathbb{C}G(\boldsymbol{\nu})$. Applying the total Chern class $c(-) = 1 + c_1(-) + c_2(-) + \cdots$ to this relation yields
\[
\prod_{j=1}^\ell c(\gamma_j) = c(\varepsilon_{\mathbb{C}}^n) = 1 \quad \in H^*\big(\mathbb{C}G(\boldsymbol{\nu}); \mathbb{Z}\big).
\]

By a classical result of Borel, the integral cohomology algebra $H^*\big(\mathbb{C}G(\boldsymbol{\nu}); \mathbb{Z}\big)$ is generated by the Chern classes of the canonical bundles $\gamma_1, \dots, \gamma_\ell$. Specifically, letting $c_{i,j} := c_i(\gamma_j) \in H^{2i}\big(\mathbb{C}G(\boldsymbol{\nu}); \mathbb{Z}\big)$ denote the $i$-th Chern class of $\gamma_j$ for $1 \le j \le \ell$ and $1 \le i \le n_j$, the cohomology ring admits the presentation
\[
H^*\big(\mathbb{C}G(\boldsymbol{\nu}); \mathbb{Z}\big) \;\cong\; \mathbb{Z}\big[c_{i,j} \mid 1 \le j \le \ell, \; 1 \le i \le n_j\big]\big/\langle h_1, h_2, \dots, h_n \rangle,
\]
where the relation generators $h_k$ of degree $2k$ are defined via the polynomial identity
\[
1 + \sum_{k=1}^n h_k = \prod_{j=1}^\ell \left(1 + \sum_{i=1}^{n_j} c_{i,j}\right).
\]

When $\ell = 2$ and $\boldsymbol{\nu} = (k, n-k)$, the space $\mathbb{C}G(k, n-k)$ becomes the complex Grassmannian $\mathbb{C}G_{k,n}$ of $k$-planes in $\mathbb{C}^n$. Here, we have two canonical vector bundles over the Grassmannian: $\gamma_1$ of rank $k$ and $\gamma_2$ of rank $n-k$. Setting $c_i = c_i(\gamma_1)$ and $\bar{c}_j = c_j(\gamma_2)$, the condition $c(\gamma_1)c(\gamma_2) = 1$ gives the presentation
\begin{equation}\label{cohom of Grassmannian unreduced}
    H^*\big(\mathbb{C}G_{k,n}; \mathbb{Z}\big) \;\cong\; \frac{\mathbb{Z}[c_1, \dots, c_k, \bar{c}_1, \dots, \bar{c}_{n-k}]}{\left\langle \sum_{p+q=m} c_p \bar{c}_q \;\middle|\; 1 \le m \le n \right\rangle}.
\end{equation}
Because $c(\gamma_2) = c(\gamma_1)^{-1}$, each generator $\bar{c}_j$ can be written recursively as a polynomial in $c_1, \dots, c_k$. Eliminating $\bar{c}_1, \dots, \bar{c}_{n-k}$ yields the well-known reduced presentation
\begin{equation}\label{cohom of Grassmannian unreduced}
    H^*\big(\mathbb{C}G_{k,n}; \mathbb{Z}\big) \;\cong\; \frac{\mathbb{Z}[c_1, \dots, c_k]}{\langle h_{n-k+1}, \dots, h_n \rangle},
\end{equation}
where $h_k$ denotes the $2k$-th degree component of $(1 + c_1 + \dots + c_k)^{-1}$.

Over the quaternions $\mathbb{H}$, an analogous construction yields the quaternionic partial flag manifold $\mathbb{H}G(\boldsymbol{\nu}) = Sp(n)/\big(Sp(n_1) \times \cdots \times Sp(n_\ell)\big)$. Its integral cohomology ring structure mimics the complex setting precisely: replacing Chern classes $c_{i,j}$ with Pontryagin classes $e_{i,j} \in H^{4i}\big(\mathbb{H}G(\boldsymbol{\nu}); \mathbb{Z}\big)$ doubles the degrees of both the generators and the relation ideal.

\subsection{$\sq$-cohomology}
Let us first recall some background on $\sq$-cohomology and state a few results which will be useful in our context.

For any finite CW complex $X$ with only even dimensional cells, the Steenrod square operation
$\mathrm{Sq}^2\colon H^*(X;\mathbb Z/2)\to H^{*+2}(X;\mathbb Z/2)$
satisfies $\mathrm{Sq}^2\circ \mathrm{Sq}^2=\mathrm{Sq}^3\circ \mathrm{Sq}^1=0$ as a consequence of the Adem
relations. Hence $H^*(X;\mathbb Z/2)$ forms a cochain
complex with differentials given by $\sq$. One may therefore define the $\mathrm{Sq}^2$-cohomology of $X$ by
$$H^*(X;\mathrm{Sq}^2):=\mathrm{Ker}(\mathrm{Sq}^2)/\im(\mathrm{Sq}^2).$$
The grading on $H^*(X;\mathbb Z/2)$ induces a natural grading on
$H^*(X;\mathrm{Sq}^2)$. Moreover, the cup product on $H^*(X;\mathbb Z/2)$ descends
to a well-defined multiplication on $H^*(X;\mathrm{Sq}^2)$. Consequently,
$H^*(X;\mathrm{Sq}^2)$ has the structure of a graded
$\mathbb Z/2$-algebra.

Suppose that $(X,A)$ is a pair of CW complexes with cells only in even dimensions. Since the odd cohomology groups vanishes, the long exact sequence of the pair gives the short exact sequences
\[
0\longrightarrow H^{2k}(X,A;\mathbb Z/2)
\xrightarrow{j^*} H^{2k}(X;\mathbb Z/2)
\xrightarrow{i^*} H^{2k}(A;\mathbb Z/2)
\longrightarrow 0.
\]
They form a short exact sequence of cochain complexes, with differentials given by $\mathrm{Sq}^2$. The associated long exact sequence in $\sq$-cohomology has a connecting homomorphism
\[
\delta_{\mathrm{Sq}^2}\colon
H^{2k}(A;\sq)
\longrightarrow
H^{2k+2}(X,A;\sq),
\]
which is defined as follows. Given $[a]\in H^{2k}(A;\sq)$, choose $x\in H^{2k}(X;\mathbb Z/2)$ such that $i^*(x)=a$. By naturality of $\sq$,
\[
i^*(\mathrm{Sq}^2(x))
=\mathrm{Sq}^2(i^*(x))
=\mathrm{Sq}^2(a)=0.
\]
Hence, by exactness, there exists a unique
$y\in H^{2k+2}(X,A;\mathbb Z/2)$ such that $j^*(y)=\mathrm{Sq}^2(x).$
We define $\delta_{\mathrm{Sq}^2}([a])=[y]$.
The commutativity $i^*\circ\sq =\sq \circ i^*$ and $j^*\circ\sq =\sq \circ j^*$, together with the injectivity of $j^*$, ensures that this map is well-defined.

Consequently, we obtain the long exact sequence
\begin{equation}\label{long exact seqn in sq cohom}
    \begin{aligned}
        \cdots\longrightarrow&
        H(X,A;\sq)
        \xrightarrow{j^*}
        H^{2k}(X;\sq)
        \xrightarrow{i^*}
        H^{2k}(A;\sq)\\
        \xrightarrow{\delta_{\mathrm{Sq}^2}}&
        H^{2k+2}(X,A;\sq)
        \xrightarrow{j^*}
        H^{2k+2}(X;\sq)
        \xrightarrow{i^*}
        H^{2k+2}(A;\sq)
        \longrightarrow\cdots.
\end{aligned}
\end{equation}

The mod-$2$ cohomology algebra of the complex Grassmannian
$\mathbb{C}G_{k,n})$ is given by
\begin{equation}\label{mod 2 cohom of CGkn}
    H^*(\mathbb{C}G_{k,n};\mathbb Z/2)
\cong
\mathbb Z/2[c_1,c_2,\ldots,c_k,\bar c_1,\bar c_2,\ldots,\bar c_{n-k}]
\big/
\langle h_1,h_2,\ldots,h_n\rangle,
\end{equation}
where $c_i$ and $\bar c_j$ denote the mod-$2$ reduced Chern classes of the canonical
bundle $\gamma_k$ and its orthogonal complement bundle $\gamma_k^\perp$, respectively, and
$h_r=\sum_{i+j=r} c_i\bar c_j$.

One easily checks that $c_{2i}^2$ and $\bar c_{2i}^2$ in \eqref{mod 2 cohom of CGkn} are $\sq$-cohomology classes. Moreover, the differential $\sq$ acts on the mod 2 reductions of Chern classes as:
\begin{equation}\label{sq act on x2i x2i+1}
    \sq x_{2i}=x_{2i+1}+x_1x_{2i},\quad \sq x_{2i+1}=x_1x_{2i+1},
\end{equation}
where $x_{2i}$ denotes either $c_{2i}$ or $\bar c_{2i}.$ Applying \eqref{sq act on x2i x2i+1}, when $(k,n-k)=(2p+1,2q+1)$, 
\begin{align*}
    \sq (c_{2p}\bar c_{2q+1})= h_1c_{2p}\bar c_{2q+1}+h_n\in \langle h_1,\ldots, h_n\rangle.
\end{align*}
Hence, it follows that $c_{2p}\bar c_{2q+1}$ is also a $\sq$-cohomology class.

We now recall the following result by Hara and Kono.

\begin{theorem}\cite[Proposition~2]{hara-kono1}\label{sq2 cohom of grassmannian}
Consider the algebra
\[
\Re=\mathbb Z/2[c_2^2,\dots,c_{2p}^2,\; \bar c_2^2,\dots,\bar c_{2q}^2]
\big/\langle h_2^2,\dots,h_{2p+2q}^2\rangle ,
\] where $h_{2r}^2=\sum _{r=i+j}c_{2i}^2\bar c_{2j}^2.$
Set $(k,n-k)=(2p+\epsilon_1, 2q+\epsilon_2)$ where $\epsilon_1, \epsilon_2\in \{0, 1\}.$\\
Then the following isomorphisms of $\mathbb Z/2$-modules hold:
\[
H^*(\mathbb C G_{k,n};\sq)\cong
\begin{cases}
\Re, & \text{if $(\epsilon_1, \epsilon_2)\neq(1,1)$},\\
\Re\oplus c_{2p}\bar c_{2q+1}\Re,
& \text{if $(\epsilon_1, \epsilon_2)=(1,1)$,}
\end{cases}
\]
where $c_{2i}^2$ and $\bar c_{2j}^2$ correspond to the mod 2  reduced Chern classes of the canonical bundles, $c_{2i}(\gamma_k)$ and $c_{2j}(\gamma_k^\perp)$, respectively.
\end{theorem}

The $\sq$-cohomology of complex partial flag manifolds are computed in \cite{KKO2}.

\begin{proposition}\cite[Proposition 3.3]{KKO2}\label{sq cohom of CG(nu)}
Let $\mathcal N^{\boldsymbol{\nu}}_\odd$ denote the number of odd entries in a partition $\boldsymbol{\nu}=(n_1, \ldots n_\ell)$ of $n$. Then the $\sq$-cohomology of $\mathbb CG(\boldsymbol{\nu})$ is given by
\[
    H^*(\mathbb CG(\boldsymbol{\nu});\sq)\cong
    \begin{cases}
        \Re, & \text{if }\mathcal N^{\boldsymbol{\nu}}_\odd\le 1,\\
        \Re\otimes\Delta \big(\{\vartheta_i: 1\le i\le \mathcal N\}\big), & \text{if } \mathcal N^{\boldsymbol{\nu}}_\odd> 1,\text{ $n$ is odd,}\\
        \Re\otimes \Delta \big(\{\vartheta_i: 1\le i\le \mathcal N+1\}\big), & \text{if }\mathcal N^{\boldsymbol{\nu}}_\odd>1,\text{ $n$ is even,}
    \end{cases}
    \]
 where
    \[
    \Re=\mathbb Z/2[c_{2i,j}^2 :  1\le 2i \le n_i,\; 1\le j \le \ell ]\big/\langle f_{2t}^2 :  1\le t\le \lfloor \boldsymbol{\nu}/2\rfloor \rangle,
    \]provided $f_{2t}^2=  \sum_{i_1+\cdots i_\ell=t} c_{2i_1,1}^2\cdots c_{2i_\ell, \ell}^2$,
     $\deg(\vartheta_i)=8(\lfloor \boldsymbol{\nu}/2\rfloor+i)-2$ for $i=1, \ldots, \mathcal N$, $\deg(\vartheta_{\mathcal N+1})=2n-2\equiv 2\pmod 4,$ and $\Delta$ denotes a simple system of generators.

\end{proposition}
The squares $\vartheta_i^2=0$ in the above proposition follows from Theorem~\ref{Thm sq cohom of partial flag bundle}.

As a consequence of Theorem~\ref{sq2 cohom of grassmannian}, one observes that for the
$\sq$-cohomology of complex projective spaces, $\Re=\mathbb Z/2.$ In fact, one obtains the following:
\begin{equation}\label{sq2 cohom of CPn}
    H^*(\mathbb C P^n;\sq)\cong
\begin{cases}
\mathbb Z/2, & \text{if $n=2p$},\\
\mathbb Z/2\oplus \bar c_{2p+1}\mathbb Z/2, &  \text{if $n=2p+1$.}
\end{cases}
\end{equation}

We recall the following lemma from \cite{KKO2}, which will be used in the computation of the $\sq$-cohomology groups. It has also been applied in \cite{hara-kono1, hara-kono2, kishimoto-ohsita, KKO1}.

\begin{lemma}\cite[Lemma 3.1]{KKO2}\label{lemma on DGA}
Let $(A,d)$ be a differential graded algebra (DGA) over the field $\mathbb Z/2$. The following conclusions on $d$-cohomology  as $H^*(A;d)$-modules hold.

\begin{enumerate}
\item Suppose for $a\in A^n$, $da$ is a non-zero divisor in $A$. Then
\[
H^*(A/\langle da\rangle ;d)\cong  H^*(A;d)\oplus aH^*(A;d).
\]

\item Suppose for $a\in A^n$, $\{a,da\}$ is a regular sequence.

\begin{enumerate}
\item If $a^2=0$ in $H^*(A;d)$, then for $b\in A^{2n-1}$ with $d(b)=a^2$,
\[
H^*(A/\langle a,da\rangle ;d)\cong H^*(A;d)\oplus b H^*(A;d).
\]

\item If $a^2$ is not a zero-divisor in $H^*(A;d)$, then
\[
H^*(A/\langle a,da\rangle;d)\cong H^*(A;d)/\langle a^2\rangle.
\]
\end{enumerate}
\end{enumerate}
\end{lemma}

\subsection{AHSS for $KO$-theory}

 The coefficient ring of $KO$-theory is the graded ring
\[
KO^*(\{\mathrm{pt}\})=\bigoplus_{n\in\mathbb Z} KO^n(\{\mathrm{pt} \}),
\]
which is $8$-periodic. Its additive structure is given by

\[
\begin{array}{c|cccccccc}
n\bmod 8 
& 0 & -1 & -2 & -3 & -4 & -5 & -6 & -7 \\ \hline
KO^n(\{\mathrm{pt}\})
& \mathbb Z 
& \mathbb Z/2 
& \mathbb Z/2 
& 0 
& \mathbb Z 
& 0 
& 0 
& 0
\end{array}
\]

As a graded ring,
\[
KO^*(\mathrm{\{\mathrm{pt}\}})\cong
\mathbb Z[\eta,\lambda, \beta,\beta^{-1}]\big/
\langle 2\eta,\;\eta^3,\;\eta\lambda,\;\lambda^2-4\beta\rangle,
\]
where $\deg\eta=-1$, $\deg \lambda=-4$, and  $\deg \beta=-8$.

Let $X$ be a finite CW complex. The Atiyah--Hirzebruch spectral sequence (AHSS) for $KO$-theory of $X$ has the second page
\[
E_2^{p,q}=H^p\!\left(X;KO^q(\{\mathrm{pt}\})\right)
\;\Longrightarrow\;
KO^{p+q}(X),
\]
with differentials $d_2\colon E_2^{p,*}\longrightarrow E_2^{p+2,*-1}$ given by
\begin{equation}\label{d2 on E2}
    d_2^{p,*}=
\begin{cases}
\sq \rho_2, & \text{if $q \equiv 0 \pmod 8$}\\
\sq, &  \text{if $q\equiv -1\pmod 8$}\\
0, & \text{otherwise, }
\end{cases}
\end{equation}
where $\rho_2: H^*(X;\mathbb Z)\to H^*(X;\mathbb Z/2)$ denotes the mod 2 reduction.

Let us recall some results from the literature that will be useful for our study.

We begin with a result by Hoggar.
\begin{lemma}\cite[Lemma~2.1]{hoggar}\label{KO groups of even spaces}
    Let $X$ be a finite CW complex with cells only in even dimensions. Then
    \begin{align*}
        KO^{2i}(X)&\cong (\mathbb Z/2)^{t_{i+1}}\oplus \mathbb Z^{s_i},\quad \text{for some }t_i,s_i,\\
        KO^{2i+1}(X)&\cong (\mathbb Z/2)^{t_{i+1}}, \text{ the $\mathbb Z/2$-part of $KO^{2i}(X)$.}
    \end{align*}
\end{lemma}

The following lemma due to Kishimoto, Kono, and Ohsita, is useful to compute ranks of the torsion part in $KO$-groups from $\sq$-cohomology.

\begin{lemma}\cite[Lemma~2.4]{KKO2}\label{poincare series}
Let $X$ be a finite CW complex with cells only in even dimensions and $s_i, t_i$ be as in \ref{KO groups of even spaces}. Let $P_X(t)$ and $Q_X(t)$ denote the Poincar\'e polynomials of $H^*(X;\mathbb{Q})$ as $\mathbb Q$-vector space and $\bigoplus_{p\ge0}E_\infty ^{p,-1}(X)$ as $\mathbb Z/2$-vector space, respectively. Then 
\[
s_0=s_{-2}=\frac{1}{2}\Big(P_X(1)+P_X(\sqrt{-1})\Big), \quad s_{-1}=s_{-3}=\frac{1}{2}\Big(P_X(1)-P_X(\sqrt{-1})\Big), \quad \text{and}
\]
\[
\begin{bmatrix}
t_0\\
t_{-1}\\
t_{-2}\\
t_{-3}
\end{bmatrix}
=
\frac{1}{4}
\begin{bmatrix}
1 & 1 & 2 & 0\\
1 & -1 & 0 & -2\\
1 & 1 & -2 & 0\\
1 & -1 & 0 & 2
\end{bmatrix}
\begin{bmatrix}
Q_X(1)\\
Q_X(\sqrt{-1})\\
\operatorname{Re}\, Q_X(\alpha)\\
\operatorname{Im}\, Q_X(\alpha)
\end{bmatrix}, \quad \text{where }\alpha=(1+\sqrt{-1})/\sqrt{2}.
\] 
\end{lemma}

We shall need the following lemma.
\begin{lemma}\cite[Lemma 2.2]{KKO2}\label{mu(dr y)}
    Consider two CW complexes $X,Y$ with only even dimensional cells. Assume the following
    \begin{enumerate}
        \item The AHSS for $KO^*(X)$ collapses at $E_3$-page.
        \item There exist a continuous map $\mu: X \times Y\to Y$ such that, in $\sq$-cohomology,
        \[
        \mu^*(y)=1\otimes y + \sum x_i\otimes y_i, \text{ where } \deg x_i>0\text{ for each }i.
        \]
    \end{enumerate}
    Then, for the first non-trivial differential $d_r$ with $r\ge 3$ and an element $y\in H^p(Y;\sq)$ of minimum possible degree satisfying $d_r^{p,-1}(y)\neq 0$, we have $\mu^*(d_ry)=1\otimes d_ry.$
\end{lemma}

The following is a result of Hara and Kono concerning the first nontrivial differential $d_r$ with $r\ge 3$.
\begin{proposition}\cite[Proposition~1]{hara-kono1}\label{first nonzero dr}
    Let $X$ be  a CW complex with only even dimensional cells and $E_r^{*,*}$ be its AHSS of $KO$-theory. Then we have 
    $$\bigoplus_{P\ge 0} E^{p,-1}_3(X)\cong H^*(X,\sq)\quad \text{as $\mathbb Z/2$-vector spaces.}$$ If there is non trivial differential $d_r$ with $r\ge 3$, for the first one
    $$d_r: E^{*,0}_r\longrightarrow E_{r}^{*,1-r}, \ \ r\equiv 2\pmod 8,$$
    and there exists $x\in E^{*,0}_r$ such that $\eta x\neq0 $ and $d_r(\eta x)=\eta d_rx\neq 0.$
\end{proposition}

The following corollary follows as a consequence of Proposition~\ref{first nonzero dr}.
\begin{corollary}\label{d*,-1=0 implies AHSS collapse}
    Let $X$ be a CW complex whose cells are concentrated in even dimensions. Suppose that for some $r \geq 3$, $d_r$ is the first possible nontrivial differential in the AHSS for $KO^*(X)$, and that all differentials
    \[
        d_r^{*, -1} \colon E_r^{*, -1}(X) \to E_r^{*+r, -r}(X) \quad \text{vanish.}
    \]Then the AHSS for $KO^*(X)$ collapses at the $E_3$-page.
\end{corollary}\label{dr{*,-1}=0}
\begin{proof}
    If possible, let $d_r$ be the first nontrivial differential in the AHSS $KO^*(X)$. Then, by Proposition~\ref{first nonzero dr}, we have $r\equiv2\pmod 8$ and there exist some $x\in E^{*,0}_r(X)$ such that
    \[
        d_r^{*,0}(x)\neq 0, \quad d_r^{*,-1}(\eta x)=\eta\, d_r^{*,0}(x)\neq 0,
    \]
    where $\eta x\in E^{*,-1}_r(X)$. This contradicts the vanishing of $d_r^{*,-1}$. Hence, $d_r^{*,0}=0.$

    Since $X$ has cells only in even dimensions, the only odd value of $q$ for which $E^{*,q}_3(X)$ can possibly be nonzero is $q=-1$. Therefore, for any differential with $q\neq0,-1$
    \[
        d_r^{*,q}:E^{*,q}_r(X)\longrightarrow E^{*+r,q-r+1}_r(X),
    \]
    either the domain or the codomain is zero, since $r\equiv 2\pmod 8$. Thus, using the hypothesis that $d_r^{*,-1}=0$, one can conclude that $d_{r}^{*,*}=0.$ Since $r$ is the least possible integer in $\{3,4,\ldots\}$ for which a nonzero differential could occur, it follows that all differentials vanish. Consequently, the AHSS for the $KO$-theory of $X$ collapses at the $E_3$-page.
\end{proof}

\begin{remark}\label{AHSS collapse implies KO groups}
    Using Lemma~\ref{KO groups of even spaces}, Lemma~\ref{poincare series}, and Proposition~\ref{first nonzero dr}, one can determine the $KO$-groups of a CW complex $X$ whose cells are concentrated in even dimensions, in terms of $\sq$-cohomology groups, under the assumption that the AHSS for $KO^*(X)$ collapses at the $E_3$-page. This observation reduces the computation of the $KO$-groups of $X$ to two key problems:
    \begin{enumerate}
        \item computing the $\sq$-cohomology groups of $X$; and
        \item proving that the Atiyah-Hirzebruch spectral sequence collapses at the $E_3$-page.
    \end{enumerate}
\end{remark}


\section{Cohomology of partial flag bundles associated to vector bundles}

In this section, we compute the cohomology algebras of partial flag bundles associated to a vector bundle. We believe that the cohomology algebras in question are already known to some experts; however, we have been unable to locate a suitable reference. For the sake of completeness, we therefore include the relevant details and computations of these cohomology algebras.

First, let us focus on complex partial flag bundles.

Recall that, corresponding to a partition $\boldsymbol{\nu}=(n_1, \ldots, n_\ell)$ of $n$ into natural numbers (where $\sum_{i=1}^\ell n_i = n$), the complex partial flag manifold $\mathbb C G(\boldsymbol{\nu})$ is the homogeneous space $U(n)/(U(n_1)\times \cdots \times U(n_\ell))$.

Let $\omega$ be a complex vector bundle of rank $n$ over a base space $B$. The \emph{associated complex partial flag bundle} corresponding to $\boldsymbol{\nu}$ of $\omega$ is the fibre bundle
\[
p\colon \mathbb{C}G(\boldsymbol{\nu})(\omega)\longrightarrow B
\]
whose fibre over $b\in B$ is the complex partial flag manifold $\mathbb CG(\boldsymbol{\nu})$ parametrizing mutually orthogonal decompositions of the fibre $\omega_b \cong \mathbb C^{n}$ into $\ell$ subspaces of ranks $n_1, \ldots, n_\ell$. Over $\mathbb{C}G(\boldsymbol{\nu})(\omega)$, there exist canonical universal subbundles $\gamma_1, \ldots, \gamma_\ell$ of ranks $n_1, \ldots, n_\ell$ respectively, satisfying the bundle isomorphism
\[
\bigoplus_{i=1}^\ell \gamma_i \;\cong\; p^*\omega.
\]

The restriction of each canonical bundle $\gamma_i$ to any fibre yields the canonical bundles over $\mathbb{C}G(\boldsymbol{\nu})$. We continue to denote these restricted bundles by $\gamma_i$. By the naturality of Chern classes, the Chern classes of $\gamma_i$ over the fibre, namely $c_1(\gamma_i), \ldots, c_{n_i}(\gamma_i)$, extend to Chern classes of $\gamma_i$ over $\mathbb{C}G(\boldsymbol{\nu})(\omega)$.  It is well known that the integral cohomology algebra $H^*(\mathbb{C}G(\boldsymbol{\nu});\mathbb{Z})$ is generated by the Chern classes of the canonical bundles $\gamma_1, \ldots, \gamma_\ell$. Hence, the hypotheses of the Leray-Hirsch theorem are satisfied for the fibre bundle
\[
\mathbb{C}G(\boldsymbol{\nu}) \hookrightarrow \mathbb{C}G(\boldsymbol{\nu})(\omega) \stackrel{p}{\twoheadrightarrow} B.
\]
The Leray-Hirsch isomorphism gives an isomorphism of graded $H^*(B;\mathbb Z)$-modules:
\[
H^*(\mathbb{C}G(\boldsymbol{\nu})(\omega);\mathbb Z) \;\cong\; H^*(B;\mathbb Z)\otimes H^*(\mathbb{C}G(\boldsymbol{\nu});\mathbb Z).
\]

The associated Grassmannian bundles are special cases.
When $\ell = 2$ and $\boldsymbol{\nu} = (k, n-k)$, the partial flag manifold $\mathbb{C}G(k, n-k)$ reduces to the complex Grassmannian manifold $\mathbb{C}G_{k,n}$. In this case, the associated partial flag bundle $\mathbb{C}G(k, n-k)(\omega)$ is precisely the associated Grassmannian bundle $\mathbb{C}G_k(\omega)$ parametrizing rank-$k$ subbundles of $\omega$. The two canonical bundles $\gamma_1$ and $\gamma_2$ satisfy the Whitney sum relation to $\gamma_1 \oplus \gamma_2 \cong p^*\omega$.

In the special case $\boldsymbol{\nu}=(1, n-1)$ (or $k=1$), the space $\mathbb{C}G(1, n-1)(\omega)$ is the projectivization $\mathbb{C}P(\omega)$. In this situation, the Leray-Hirsch theorem implies not only the $H^*(B;\mathbb Z)$-module structure but also the cohomology ring structure. Indeed, $H^*(\mathbb{C}P(\omega);\mathbb{Z})$ is generated as an $H^*(B;\mathbb{Z})$-module by $y = c_1(\gamma_1)$, the first Chern class of the tautological line bundle $\gamma_1$ over $\mathbb{C}P(\omega)$. The vector bundle identity $\gamma_1 \oplus \gamma_2\cong p^*\omega$ implies the total Chern class identity
\[
(1 + y)\left(1 + c_1(\gamma_2) + \cdots + c_{n-1}(\gamma_2)\right) = 1 + c_1(p^*\omega) + \cdots + c_n(p^*\omega),
\]
where $p\colon \mathbb{C}P(\omega)\to B$ denotes the bundle projection. Expressing $c(\gamma_2) = (1+y)^{-1}c(p^*\omega)$ and setting the term of degree $n$ to zero yields the relation
\[
y^n - c_1(p^*\omega)y^{n-1} + c_2(p^*\omega)y^{n-2} - \cdots + (-1)^n c_n(p^*\omega) = 0
\]
in the cohomology ring $H^*(\mathbb{C}P(\omega);\mathbb{Z})$. Consequently, the natural homomorphism
\[
H^*(B;\mathbb{Z})[y]\Big/\big\langle y^n - c_1(p^*\omega)y^{n-1} + \cdots + (-1)^n c_n(p^*\omega) \big\rangle \longrightarrow H^*(\mathbb{C}P(\omega);\mathbb{Z})
\]
is surjective. Since both rings have the same rank as $H^*(B;\mathbb{Z})$-modules by the Leray-Hirsch theorem, it is in fact an isomorphism.

However, for $\ell \ge 2$ with $\max\{n_i\} \ge 2$, the Leray-Hirsch theorem does not provide the ring structure immediately. In this context, we have Theorem \ref{cohomology of partial flag bundle} for the ring structure, where we show that the integral cohomology algebra $H^*(\mathbb{C}G(\boldsymbol{\nu})(\omega);\mathbb{Z})$ is generated by the Chern classes of $\gamma_1, \ldots, \gamma_\ell$ over $\mathbb{C}G(\boldsymbol{\nu})(\omega)$ with coefficients coming from $H^*(B;\mathbb Z)$, and the relations are determined by the canonical vector bundle relation $\bigoplus_{i=1}^\ell \gamma_i \cong p^*\omega$, which yields the total Chern class relation
\[
\prod_{i=1}^\ell c(\gamma_i) = c(p^*\omega).
\]
Before proving the theorem, we begin with a few lemmas and some useful observations. Recall the following definition.
\begin{definition}
    a sequence $a_1, a_2, \ldots, a_r$ in a commutative ring $R$ is called a \emph{regular sequence} if $a_1$ is not a zero divisor in $R$, and for each $i>1$, the element $a_i$ is not a zero divisor in the quotient ring $R/\langle a_1,\ldots,a_{i-1}\rangle$. 
\end{definition}

We need the following proposition from \cite{NO}.

\begin{proposition}\cite[Proposition~3.10]{NO}\label{filtered regular sequence}
Let $R$ be a filtered ring with an exhaustive filtration
$F_\bullet R$, and let $M$ be a filtered $R$-module with
an exhaustive filtration $F_\bullet M$. Suppose that every
$R$-submodule of $M$ is closed in the topology induced by
the given filtration.

Let $r_1,\ldots,r_n\in R$, and denote by
$a_i\in G(R)$ the image of $r_i$ in the associated graded
ring $G(R)$. If the homogeneous elements
$a_1,\ldots,a_n$ form a regular sequence on $G(M)$, then
$r_1,\ldots,r_n$ form an $M$-regular sequence.

Moreover, for every $1\leq k\leq n$, there is an
isomorphism of graded $G(R)$-modules
\[
G\left(M/\sum_{i=1}^k r_iM\right)
\cong
G(M)\bigg/\sum_{i=1}^k a_iG(M),
\]
where the quotient on the left is equipped with the
filtration induced by that of $M$.
\end{proposition}

As a consequence of the Proposition \ref{filtered regular sequence}, we have the following lemma.

\begin{lemma}\label{regularity and torsion free}
For a commutative ring $R$, consider $S=R[x_1,x_2,\ldots,x_k]$. 
Then, for any $r_1,r_2,\ldots,r_t\in R$,
\begin{enumerate}
    \item If $f_1, \ldots, f_t$ form a regular sequence of homogeneous polynomials in $S$, then the sequence $f_1+r_1,\ f_2+r_2,\ \ldots,\ f_t+r_t$ also
form a regular sequence in $S$. 
\item If the quotient algebra $A:=S/\langle f_1, \ldots, f_t\rangle$ is a free $\mathbb Z$-module, then the quotient  algebra $S/\langle f_1+r_1,f_2+r_2,\ldots,f_t+r_t\rangle$
is also a free $\mathbb{Z}$-module.
\end{enumerate}
 
\end{lemma}

\begin{proof}
Let the gradation on $S$ be such that the elements of $R$ have degree zero and the degree of each $x_i$ is positive. Consider $S$ with the degree filtration
\[
F_nS=\bigoplus_{0\le j\leq n}S^j,\qquad n\in\mathbb Z,
\]
where $S^j$ consists of polynomials of degree $j$. This filtration is exhaustive
and discrete. Consequently, every $S$-submodule of $S$
is closed in the induced filtration topology.

Moreover, the associated graded ring $G(S)$ is naturally
isomorphic to $S$. Since each $r_i\in R$ has degree zero
and $\deg(f_i)>0$, the initial form of $f_i+r_i$ in
$G(S)$ is precisely $f_i$.

Let $B:=S/\langle f_1+r_1,\ldots,f_t+r_t\rangle.$
Applying Proposition \ref{filtered regular sequence}, with $S$ as the filtered
ring and as its own filtered module, we obtain
\begin{equation}\label{G(B)=A}
    G(B)\cong G(S)/\langle f_1,\ldots,f_t\rangle
\cong A.
\end{equation}
In particular, $f_1+r_1,\ldots,f_t+r_t$ form a regular
sequence in $S$.

Now write the grading of $A$ as
\[
A=\bigoplus_{n\geq 0}A^n.
\]
Since $A$ is a free $\mathbb{Z}$-module, each $A^n$,
being a direct summand of $A$, is projective and hence
free over $\mathbb{Z}$.
Consider the quotient filtration  $F_nB:=q(F_nS)$ on $B$, where $q: S\to B$ is the quotient map.
We have short exact sequences
\[
0\longrightarrow F_{n-1}B
\longrightarrow F_nB
\longrightarrow G_n(B)
\longrightarrow 0.
\]
Since, using \eqref{G(B)=A}, we have $G_n(B)\cong A^n$ is free over $\mathbb{Z}$, these sequences split as sequences of $\mathbb{Z}$-modules. As the filtration on $B$ is exhaustive and bounded below, it follows that
\[
B\cong\bigoplus_{n\geq 0}G_n(B)
\]
as $\mathbb{Z}$-modules. Hence $B$ is free over
$\mathbb{Z}$.
\end{proof}

\subsection{The complex case}
We are now ready to prove the following theorem describing the integral cohomology ring of the associated complex partial flag bundles.

\begin{theorem}\label{cohomology of partial flag bundle}
Let $\omega$ be a complex vector bundle of rank $n$ over a finite CW complex $B$ with cells concentrated in even dimensions. Let
$\boldsymbol{\nu}=(n_1,\ldots,n_\ell)$ be a partition of $n$, and let $p\colon \mathbb{C}G(\boldsymbol{\nu})(\omega)\longrightarrow B$
be the associated complex partial flag bundle. For $1\leq j\leq \ell$,
let $\gamma_j$ denote the canonical vector bundle of rank $n_j$. Then
\begin{equation}\label{cohom presentation of flag bundles}
    H^*(\mathbb{C}G(\boldsymbol{\nu})(\omega);\mathbb Z)
\cong
H^*(B;\mathbb Z)[\;c_{i,j}\;: \;1\le i\le n_i, \; 1\le j\le \ell\;]
\big/\langle h_1,\ldots,h_n\rangle,
\end{equation}
where
\[
h_t:=
\sum_{\substack{i_1+\cdots+i_\ell=t\\0\leq i_j\leq n_j}}
c_{i_1,1}\cdots c_{i_\ell,\ell}-c_t(\omega),
\quad\text{for } 1\leq t\leq n, \text{ provided $c_{0,j}=1$ for $1\le j\le \ell$},
\]
and $c_{i,j}$ correspond to $c_i(\gamma_j)$ under the isomorphism.
\end{theorem}

\begin{proof}
Consider the graded $H^*(B;\mathbb Z)$-algebra $\mathcal S:=
H^*(B;\mathbb Z)[c_{i,j}:1\leq i\leq n_j,\;1\leq j\leq\ell],$
where the $c_{i,j}$ are formal indeterminates. Define
\[
f_t:=
\sum_{\substack{i_1+\cdots+i_\ell=t\\0\leq i_j\leq n_j}}
c_{i_1,1}\cdots c_{i_\ell,\ell}.
\]
Then $h_t=f_t-c_t(\omega).$ let $\mathcal R=\mathcal S/\langle h_1,\ldots,h_n\rangle$. The canonical bundles $\gamma_1,\ldots,\gamma_\ell$ satisfy
$\bigoplus_{j=1}^{\ell}\gamma_j\cong p^*\omega$. Hence
\[
\prod_{j=1}^{\ell}
\left(1+c_1(\gamma_j)+\cdots+c_{n_j}(\gamma_j)\right)
=
1+p^*c_1(\omega)+\cdots+p^*c_n(\omega).
\]
Comparing the terms of degree $2t$ gives
\[
\sum_{\substack{i_1+\cdots+i_\ell=t\\0\leq i_j\leq n_j}}
c_{i_1}(\gamma_1)\cdots c_{i_\ell}(\gamma_\ell)
=p^*c_t(\omega).
\]
Thus the assignment $c_{i,j}\mapsto c_i(\gamma_j)$ induces a graded
$H^*(B;\mathbb Z)$-algebra homomorphism
\[
\phi\colon\mathcal R\longrightarrow
H^*(\mathbb{C}G(\boldsymbol{\nu})(\omega);\mathbb Z).
\]
By the Leray--Hirsch theorem and the fact that the integral cohomology
of $\mathbb{C}G(\boldsymbol{\nu})$ is generated by the Chern classes
of its canonical bundles, $\phi$ is surjective. Thus, it remains to prove that $\phi$ is injective.

It is known that $f_1,\ldots,f_n$ form a regular sequence in the
polynomial ring
$\mathbb Z[c_{i,j}:1\leq i\leq n_j,\;1\leq j\leq\ell]$.
Since $H^*(B\times\mathbb{C}G(\boldsymbol{\nu});\mathbb Z)
\cong \mathcal S/\langle f_1,\ldots,f_n\rangle,$ it follows that $f_1, \ldots , f_n$ form a regular sequence in $\mathcal S.$
Hence, by Lemma~\ref{regularity and torsion free} (1), the elements
$h_i=f_i-c_i(\omega), i=1, \ldots , n$ form a regular
sequence in $\mathcal S$.

Since $f_t$ and $h_t$ have the same degree for every $t$, the quotient
algebras $\mathcal S/\langle f_1,\ldots,f_n\rangle$ and
$\mathcal S/\langle h_1,\ldots,h_n\rangle$ have the same Poincar\'e polynomial.
Thus $\mathcal R$ has the same rank as
$H^*(B\times\mathbb{C}G(\boldsymbol{\nu});\mathbb Z)$.
By the Leray--Hirsch theorem,
$H^*(\mathbb{C}G(\boldsymbol{\nu})(\omega);\mathbb Z)$ has the same
rank as $H^*(B\times\mathbb{C}G(\boldsymbol{\nu});\mathbb Z)$. Hence
$\mathcal R$ and
$H^*(\mathbb{C}G(\boldsymbol{\nu})(\omega);\mathbb Z)$ have the same
rank.

Finally, since $H^*(B;\mathbb Z)$ is torsion-free,
$H^*(B\times\mathbb{C}G(\boldsymbol{\nu});\mathbb Z)$ is torsion-free.
Applying Lemma~\ref{regularity and torsion free} (2), we conclude that $\mathcal R$ is
torsion-free. Therefore the surjective homomorphism $\phi$ is an
isomorphism. Also, by construction, $\phi$ sends the formal variable $c_{i,j}$ to the actual Chern class $c_i(\gamma_j)$. This completes the proof.
\end{proof}

We need the following remark in the next section.
\begin{remark}\label{remark alternative presentation of cohom of partial flag bundles}
     The cohomology algebra in \eqref{cohom presentation of flag bundles} admits some alternative presentations.
    Since $B$ is a finite CW complex, there is an $N\in\mathbb{N}$ such that
    $\omega$ is a subbundle of the trivial complex vector bundle
    $\varepsilon_{\mathbb{C}}^N$. Choosing a Hermitian metric on
    $\varepsilon_{\mathbb{C}}^N$, let $\omega^\perp$ denote the orthogonal
    complement of $\omega$, so that
    $\omega\oplus\omega^\perp\cong\varepsilon_{\mathbb{C}}^N$.
    The relations $h_i$, $1\leq i\leq n$, arise from the vector bundle
    relation $\bigoplus_{i=1}^{\ell}\gamma_i=p^*(\omega)$, where $\gamma_i$
    and $p$ are as in Theorem~\ref{cohomology of partial flag bundle}.
    Equivalently, using $\omega\oplus\omega^\perp\cong\varepsilon_{\mathbb{C}}^N$,
    we can use the relations $g_i$, $1\leq i\leq n$, obtained as the
    homogeneous components of
    \[
    \prod_{j=1}^{\ell}
    \big(1+\sum_{i=1}^{n_j}c_{i,j}\big)
    \big(1+\sum_{i=1}^{N-n}c_i(\omega^\perp)\big)=1.
    \]
    More precisely, the degree-$2k$ component gives
    \begin{equation}\label{defn of gi}
        g_k=h_k+\sum_{i=1}^{k-1}c_i(\omega^\perp)h_{k-i},
    \qquad 1\leq k\leq n.
    \end{equation}
    This shows that, by induction on $k$, $g_k\in\langle h_1,\ldots,h_k\rangle$ and $h_k\in\langle g_1,\ldots,g_k\rangle$.
    Thus $\langle g_1,\ldots,g_k\rangle
    =\langle h_1,\ldots,h_k\rangle, $ for $1\leq k\leq n.$
    Consequently, for every $0\leq t\leq n$,
    \[
    \langle g_1,\ldots,g_t,h_{t+1},\ldots,h_n\rangle
    =\langle h_1,\ldots,h_n\rangle
    =\langle g_1,\ldots,g_n\rangle,
    \] and $g_1,\ldots,g_t,h_{t+1},\ldots,h_n$ form a regular sequence. Therefore, the cohomology algebra $H^*(\mathbb CG(\boldsymbol{\nu})(\omega);\mathbb Z)$ admits the alternative presentation to that given in \eqref{cohom presentation of flag bundles}:
    \begin{equation}\label{alternative presentation of cohom of flag bundles}
        H^*(B;\mathbb Z)[c_{i,j}: 1\le i\le n_i,\; 1\le j\le \ell]\big/ \langle g_1, \ldots,g_{t}, h_{t+1}, \ldots, h_{n}
    \rangle,\text{ for } 0\le t\le n.
    \end{equation}
\end{remark}

\subsection{The quaternionic case}
For a quaternionic vector bundle $\omega$ over $B$ let $\mathbb HG(\boldsymbol{\nu})(\omega)$ be the \emph{quaternionic partial flag bundle} of type $\boldsymbol\nu=(n_1, \ldots, n_\ell), n=\sum n_i$.
It is a fibre bundle whose fibre over $b\in B$ is the space of orthogonal decompositions
$\omega_b=V_1\oplus\cdots\oplus V_\ell$ with $\dim_{\mathbb H}V_j=n_j$.
Consequently $\mathbb HG(\boldsymbol\nu)(\omega)$ carries tautological
quaternionic bundles $\gamma_1,\ldots,\gamma_\ell$ with
$\operatorname{rank}_{\mathbb H}\gamma_j=n_j$ and
$\gamma_1\oplus\cdots\oplus\gamma_\ell\cong\pi^*\omega$. The special cases
$\boldsymbol\nu=(1,n-1)$ and $\boldsymbol\nu=(k,n-k)$ give the quaternionic
projective bundle $\mathbb HP(\omega)$ and the quaternionic Grassmannian
bundle, respectively.

To describe the cohomology, we use the symplectic (quaternionic Pontryagin)
classes. For a quaternionic vector bundle $\omega$ with underlying complex
bundle $\omega_{\mathbb C}$, define
\[
q_i(\omega):=(-1)^i\,c_{2i}(\omega_{\mathbb C})\in H^{4i}(B;\mathbb Z),
\qquad q(\omega)=1+q_1(\omega)+q_2(\omega)+\cdots .
\]
Since the complex vector bundle $\omega_{\mathbb C}$ is of the form $\eta\oplus \bar \eta$, for some complex vector bundle $\eta,$ the odd Chern classes of $\omega_{\mathbb C}$ vanish. Write $q_{i,j}:=q_i(\gamma_j)$ for
$1\le i\le n_j$ and $1\le j\le\ell$. The fibre
$\mathbb HG(\boldsymbol{\nu})$ has torsion-free cohomology concentrated in degrees divisible by $4$. 

Following an argument analogous to that in the proof of Theorem~\ref{cohomology of partial flag bundle}, we obtain an isomorphism of $H^*(B;\mathbb Z)$-algebras
\begin{equation}\label{cohom algebra of quaternionic partial flag bundles}
H^*\big(\mathbb HG(\boldsymbol\nu)(\omega);\mathbb Z\big)\;\cong\;
H^*(B;\mathbb Z)\big[q_{i,j}: 1\le i\le n_j,\ 1\le j\le\ell\big]
\Big/\Big\langle \prod_{j=1}^{\ell}q(\gamma_j)=q(\omega)\Big\rangle .
\end{equation}
Explicitly, the relations are
$\sum_{i_1+\cdots+i_\ell=k}q_{i_1,1}\cdots q_{i_\ell,\ell}=q_k(\omega)$
for $1\le k\le n$.


\section{$\sq$-cohomology of associated partial flag bundles}\label{sec:Sq2}

This section studies the $\sq$-cohomology of complex and quaternionic partial flag bundles associated to complex vector bundles.

In the study of $KO$-theory of complex partial flag manifolds in \cite{KKO2}, the authors carried out intricate computations to determine $\sq$-cohomology as $\mathbb{Z}_2$-modules. However, their techniques are quite involved and impressive, yet they do not readily generalize to more general settings. In this context, we establish the following result for a class of associated complex Grassmannian bundles, providing a tool for studying the $\sq$-cohomology of a broad class of spaces, including certain complex and quaternionic partial flag manifolds.

We first fix the notation used throughout this and the subsequent sections.
\begin{notation}\label{notations related to nu}
    Throughout this and the subsequent sections, $\omega$ is assumed to be a complex vector bundle over a finite CW complex $B$ whose cells are concentrated in even dimensions.
    For an associated partial flag bundle $\mathbb CG(\boldsymbol{\nu})(\omega)$, $\boldsymbol{\nu}=(n_1,\ldots, n_\ell)$ is a partition on $n,$
    we denote by $\mathcal{N}^{\boldsymbol{\nu}}_{\mathrm{odd}}$ the number of odd entries of $\boldsymbol{\nu}$ and use the notation 
    \[
    \left\lfloor\frac{\boldsymbol{\nu}}{2}\right\rfloor
    :=\sum_{i=1}^{\ell}\left\lfloor\frac{n_i}{2}\right\rfloor
    \]
    Indeed, writing $n_i=2\lfloor n_i/2\rfloor+\varepsilon_i$, where
$\varepsilon_i\in\{0,1\}$ records whether $n_i$ is odd, and summing over
$i$ gives
$n=2\lfloor\boldsymbol{\nu}/2\rfloor+
\mathcal{N}^{\boldsymbol{\nu}}_{\mathrm{odd}}$.
\end{notation}

\subsection{$\sq$-cohomology of $\mathbb CG(\boldsymbol{\nu})(\omega)$ when $\mathcal N_{\mathrm{odd}}^{\boldsymbol\nu}\leq 1$}

Let us begin with the following Leray-Hirsch type theorem for $\sq $-cohomology. The proof follows the same general strategy as that of the Leray-Hirsch theorem in \cite{Hat02}, with suitable modifications.

\begin{theorem}\label{Leray Hirsch for sq2 cohom}
Let $p:E\to B$ be a fibre bundle with fibre $F$, where $B$ and $F$ are finite CW complexes with only even-dimensional cells. Suppose there exist classes $\alpha_1,\ldots,\alpha_r\in H^*(E;\sq)$ whose restrictions $i^*(\alpha_1),\ldots,i^*(\alpha_r)$ form a $\mathbb Z/2$-basis of $H^*(F;\sq)$, where $i:F\hookrightarrow E$ is the inclusion of a fibre. Then
\[
\Phi:H^*(B;\sq)\otimes_{\mathbb Z/2}H^*(F;\sq)\longrightarrow H^*(E;\sq),\qquad [x]\otimes i^*(\alpha_j)\mapsto p^*[x]\smile\alpha_j,
\]
is an isomorphism of graded $\mathbb Z/2$-modules.
\end{theorem}

\begin{proof}
We proceed with the proof using induction on the dimension of the base space
$B$. 

The case $\dim B=0$ is immediate, since $B$ is a finite discrete space and $E$ is a disjoint union of copies of the fibre $F$. Assume that the result holds for all finite CW complexes of dimension strictly less than $n$ and $\dim B=n$. Denote $V:=H^*(F;\sq).$

Let $B'\subset B$ be the subspace obtained by deleting one point from the interior of each $n$-cell of $B$, and define
$E':=p^{-1}(B')$. Since $B'$ deformation retracts onto the $(n-1)$-skeleton $B^{n-1}$, the induction hypothesis applies to the restriction of the bundle over $B'$. Thus, by the induction hypothesis, we have the isomorphism
\[
\Phi':
H^*(B';\sq)\otimes_{\mathbb Z/2}V
\longrightarrow H^*(E';\sq)\text{ defined by } [x]\otimes i^*(\alpha_j)
\longmapsto p^*[x]\smile\alpha_j.
\]

Consider the diagram
\[
\begin{tikzcd}[column sep=small, row sep=small, font=\scriptsize]
\cdots \arrow[r] & \Hs{B,B'}\otimes V \arrow[r]\arrow[d,"\Phi_{\mathrm{rel}}"]
& \Hs{B}\otimes V \arrow[r]\arrow[d,"\Phi"]
& \Hs{B'}\otimes V \arrow[r]\arrow[d,"\Phi'"] & \cdots \\
\cdots \arrow[r] & \Hs{E,E'} \arrow[r]
& \Hs{E} \arrow[r]
& \Hs{E'} \arrow[r] & \cdots
\end{tikzcd}
\]
Here the top row is obtained by tensoring the long exact sequence of the pair $(B,B')$ in $\mathrm{Sq}^2$-cohomology with $V=H^*(F;\sq)$. After tensoring, the long exact sequence remains exact since $H^*(F;\sq)$ is a $\mathbb Z/2$-vector space. The bottom row is the long exact sequence of the pair $(E,E')$ in $\mathrm{Sq}^2$-cohomology. The vertical maps are induced by the relative and absolute cup products in $\sq$-cohomology.

We first observe that the diagram is commutative. The commutativity
of the squares involving the maps induced by inclusions follows
from the naturality of the cup product. The commutativity of the
squares involving the connecting homomorphisms follows from the
compatibility of the connecting homomorphism with the cup product.
Indeed, for $b\in H^*(B';\sq)$ and $c=i^*(\alpha_j)\in H^*(F;\sq)$, the connecting homomorphism
satisfies
\[
\delta_{\sq}\bigl(p^*(b)\smile\alpha_j\bigr)
=
p^*(\delta_{\sq} b)\smile\alpha_j=\delta_{\sq}(p^*b)\smile \alpha_j.
\]

It remains to show that $\Phi_{\mathrm{rel}}$ is an isomorphism; the
five lemma will then imply that $\Phi$ is an isomorphism. Since
$B/B^{n-1}$ is a wedge of $n$-spheres, and
$B^{n-1}\hookrightarrow B'$ is a homotopy equivalence, we have
\[
H^*(B,B';\mathbb Z/2)
\cong
\bigoplus_{\lambda}\widetilde H^*(\mathbb S^n;\mathbb Z/2),
\]
where $\lambda$ ranges over the $n$-cells of $B$. The weak
homotopy equivalence
$p^{-1}(B^{n-1})\hookrightarrow E'$ induces an isomorphism in
relative $\mathbb Z/2$-cohomology, and hence, by excision and the triviality of
the bundle over each open $n$-cell,
\[
H^*(E,E';\mathbb Z/2)
\cong
\bigoplus_{\lambda}
H^*(\mathbb D^n\times F,\mathbb S^{n-1}\times F;\mathbb Z/2).
\]
These isomorphisms are compatible with $\mathrm{Sq}^2$ and therefore
induce the corresponding decompositions in $\mathrm{Sq}^2$-cohomology:
\begin{align*}
H^*(B,B';\sq)
&\cong
\bigoplus_{\lambda}\widetilde H^*(\mathbb S^n;\sq),\\
H^*(E,E';\sq)
&\cong
\bigoplus_{\lambda}
H^*(\mathbb D^n\times F,\mathbb S^{n-1}\times F;\sq).
\end{align*}
By the suspension isomorphism, the latter groups identify with
\[
\bigoplus_{\lambda}
\widetilde H^*(\mathbb S^n;\mathbb Z/2)
\otimes_{\mathbb Z/2}H^*(F;\sq).
\]
Here we use the compatibility of suspension with $\mathrm{Sq}^2$
and the fact that $n$ is even.

Under these identifications, $\Phi_{\mathrm{rel}}$ decomposes as
the direct sum, over the $n$-cells of $B$, of the maps
\[
\widetilde H^*(\mathbb S^n;\mathbb Z/2)
\otimes_{\mathbb Z/2}H^*(F;\sq)
\longrightarrow
H^*(\mathbb D^n\times F,\mathbb S^{n-1}\times F;\sq),
\]
induced by relative cup product with the classes
$\alpha_1,\ldots,\alpha_r$. Since the restrictions of these
classes to each fibre form a $\mathbb Z/2$-basis of
$H^*(F;\sq)$, each of these maps is an isomorphism.
Consequently, $\Phi_{\mathrm{rel}}$ is an isomorphism.

Now, by the induction hypothesis, $\Phi'$ is an isomorphism.
Hence, the commutative diagram and the five lemma imply that
\[
\Phi:
H^*(B;\sq)\otimes_{\mathbb Z/2}H^*(F;\sq)
\longrightarrow H^*(E;\sq)
\]
is an isomorphism, as required.
\end{proof}

Using Proposition~\ref{Leray Hirsch for sq2 cohom} for a class of associated complex partial flag bundles, we obtain the following proposition.

\begin{proposition}\label{sq cohom alg of partial flag bundle with N le 1}
We use the notation and conventions introduced in Notation~\ref{notations related to nu}. Suppose that $\mathcal {N}^{\boldsymbol{\nu}}_\odd\le 1$.
Then $\sq$-cohomology algebra of $\mathbb CG(\boldsymbol{\nu})(\omega)$ is given by
\[
H^*(\mathbb{C}G(\boldsymbol{\nu})(\omega);\sq)
\cong
H^*(B;\sq)[c_{2,j}^2,\ldots,c_{2m_j,j}^2\mid
1\leq j\leq\ell]\big/\langle h_2^2,\ldots,h_{2m}^2\rangle,
\]
where $n_j=2m_j+\epsilon_j$, $\epsilon_j\in\{0,1\}$,
$m=\sum_{j=1}^{\ell}m_j=\lfloor \boldsymbol{\nu}/2\rfloor$, and
\[
h_{2r}^2
=
c_{2r}(\omega)^2+
\sum_{\substack{i_1+\cdots+i_\ell=r\\ i_j\geq0}}
c_{2i_1,1}^2\cdots c_{2i_\ell,\ell}^2,
\qquad c_{0,j}=1.
\]
\end{proposition}

\begin{proof}
    Let $p: \mathbb CG(\boldsymbol{\nu})(\omega)\to B$ denote the projection of the $\mathbb CG(\boldsymbol{\nu})$-bundle. Now using the naturality of Chern classes of the canonical bundles $\gamma_i, i=1, \ldots, \ell,$ over $\mathbb CG(\boldsymbol{\nu})(\omega)$ and Proposition~\ref{sq cohom of CG(nu)}, one observes that the fibre inclusions $\iota: \mathbb CG(\boldsymbol{\nu})\hookrightarrow \mathbb CG(\boldsymbol{\nu})(\omega)$ induce  epimorphisms in $\sq$-cohomology. Thus, by applying Theorem~\ref{Leray Hirsch for sq2 cohom}, we obtain the presentation of $H^*(\mathbb CG(\boldsymbol{\nu})(\omega);\sq)$ as in the statement as $\mathbb Z/2$-module isomorphism. Therefore, it only remains to show that the isomorphism is in fact an algebra isomorphism.

    The bundle relation $\oplus_i \gamma_i=p^*(\omega)$ implies
    \begin{equation}\label{chern relation}
        \prod_{j=1}^\ell(1+\sum_{i=1}^{n_j} c_i(\gamma_j))=(1+\sum_{i=1}^nc_i(\omega)).
    \end{equation}
    Considering \eqref{chern relation} in $\mathbb Z/2$-coefficients, and then taking squares in both sides, we have
    \begin{equation}\label{squared Chern relation}
        \prod_{j=1}^\ell(1+\sum_{i=1}^{n_j} c_i(\gamma_j)^2)=(1+\sum_{i=1}^nc_i(\omega)^2).
    \end{equation}
    Note that $c_i(-)^2$ in \eqref{squared Chern relation} are $\sq$-cycles and $c_{2i+1}^2(-)=\sq(c_{2i}(-)c_{2i+1}(-))$ are $\sq$-boundaries. Since the multiplication in $\sq$-cohomology algebra is induced from the cup product in $\mathbb Z/2$-cohomology, the following relation in $\sq$-cohomology of $\mathbb CG(\boldsymbol{\nu})(\omega)$ holds:
    \begin{equation}\label{sq relation}
        \prod_{j=1}^\ell(1+\sum_{i=1}^{\lfloor n_j/2\rfloor} c_{2i}(\gamma_j)^2)=(1+\sum_{i=1}^{\lfloor n/2 \rfloor }c_{2i}(\omega)^2).
    \end{equation}
    Taking the degree-$4r$ component of \eqref{sq relation}, we obtain $h_{2r}^2=0$. This observation, together with the $\mathbb Z/2$-module isomorphism, completes the proof.
\end{proof}

\subsection{$\sq$-cohomology of $\mathbb CG(\boldsymbol{\nu})(\omega)$ when $\mathcal N^{\boldsymbol{\nu}}_\odd>1$}
We now consider the associated complex partial flag bundle of a complex vector bundle, which includes the remaining case $\mathcal{N}_\odd^{\nu}>1$ and describe its $\sq$-cohomology under a suitable assumption.

The following lemma is an extension of Proposition~3.2 of \cite{KKO2}, and its proof follows the same approach, with appropriate modifications.
\begin{lemma}\label{lemma sq cohom of mod 2m+1 relations}
Recall the presentation of the cohomology algebra of $\mathbb CG(\boldsymbol{\nu})(\omega)$ from \eqref{cohom presentation of flag bundles}. Let $\mathcal N^{\boldsymbol{\nu}}_{\odd}>1$ and $\mathcal S:=H^*(B;\mathbb Z/2)[c_{i,j}: 1\le i\le n_j, 1\le j\le \ell]$. Then the $\sq$-cohomology  of $\mathcal{S}/\langle h_i: 1\le i\le n-\mathcal{N}^{\nu}_{\odd}+1\rangle$, as $\mathbb Z/2$-module, is given by
\[
H^*(B;\sq)[c_{2,j}^2,\ldots,c_{2m_j,j}^2: 
1\leq j\leq\ell]\big/\langle h_2^2,\ldots,h_{2m}^2\rangle,
\]
where $n_j=2m_j+\epsilon_j$, $\epsilon_j\in\{0,1\}$,
$m=\sum_{j=1}^{\ell}m_j=\lfloor \boldsymbol{\nu}/2\rfloor$.
\end{lemma}
\begin{proof}
    In view of Remark~\ref{remark alternative presentation of cohom of partial flag bundles}, it is enough to compute the $\sq$-cohomology of $$\mathcal S/\langle g_i: 1\le i\le n-\mathcal N^{\boldsymbol{\nu}}_\odd+1\rangle.$$
    First we compute the $\sq$-cohomology of $\mathcal S/\langle g_1\rangle.$ In order to do that, we need to decompose $\mathcal S/\langle g_1\rangle$ into appropriate $\sq$-stable sub-modules. Using the isomorphism \eqref{cohom presentation of flag bundles}, the action of $\sq$ on $c_{i,j}$ are given by 
    \begin{equation}\label{action of sq on cij}
        \sq c_{2i,j}=c_{2i+1,j}+c_{1,j}c_{2i,j}, \quad \sq c_{2i+1,j}=c_{1,j}c_{2i+1,j}.
    \end{equation}
    Note that $g_1=h_1=\sum _{j=1}^\ell c_{1,j}+c_1(\omega).$ Consequently, using \eqref{action of sq on cij}, we have the isomorphism
    \begin{equation}\label{alternative presentation of S/<g1>}
        \mathcal S/\langle g_1 \rangle\cong H^*(B;\mathbb Z/2)[c_{2i,j}, \sq c_{2i,j}: 1\le 2i\le n_j, 1\le j \le \ell]\big/ \langle g_1\rangle.
    \end{equation}
    Let $I_{\ev}$ denote the set of all $i\in \{1, \ldots , \ell\}$ such that $n_i$ is even. Define 
    \begin{equation*}
        \mathcal S_0:= H^*(B;\mathbb Z/2)[c_{1,j}, c_{n_k,k}: 1\le j \le \ell, k\in I_{\ev} ]\big/ \langle g_1\rangle 
    \end{equation*}
    and $\mathcal S_{i,j}:=\mathbb Z/2 [c_{2i,j}, \sq c_{2i,j}],$ for $1\le 2i< n_j, 1\le j\le \ell.$ Now the presentation $\eqref{alternative presentation of S/<g1>}$ of $\mathcal S/\langle g_1\rangle$  decomposes as
    \[
    \mathcal S/\langle g_1\rangle \cong \mathcal{S}_0\otimes \big(\bigotimes_{i,j} \mathcal S_{i,j}\big),
    \]
    where $\mathcal S_0$ and each $\mathcal S_{i,j}$ are $\sq $-stable. This gives
    \begin{equation}\label{applying kunneth}
        H^*(\mathcal S/\langle g_1 \rangle;\sq )\cong H^*(\mathcal S_0;\sq  )\otimes \big(\bigotimes_{i,j} H^*(\mathcal S_{i,j};\sq)\big).
    \end{equation} Since $H^*(\mathcal S_{i,j};\sq)\cong \mathbb Z/2[c_{2i,j}^2]$, it only remains to understand $H^*(\mathcal S_0;\sq).$ Since $\mathcal N^{\boldsymbol{\nu}}_\odd>1$, without loss of generality, assume that $n_1$ is odd. Then we have an $\sq$-isomorphism $$\phi: \mathcal S_0\lr H^*(B;\mathbb Z/2)[c_{1,j}, c_{n_k,k}: 2\le j\le \ell, k\in I_{\ev}],$$ which sends $c_{1,1}\mapsto c_1(\omega)+\sum_{j=2}^\ell c_{1,j}$ and fixes all other generators.
    It follows by a straightforward computation that $$H^*(\mathcal S_0;\sq)\cong H^*(\phi(\mathcal S_0);\sq)\cong H^*(B;\sq) [c_{n_j,j}^2: j\in I_{\ev}].$$ Combining these observations with \eqref{applying kunneth}, we obtain
    \begin{equation}\label{sq cohom of S/g1}
        H^*(\mathcal S/\langle g_1\rangle )\cong H^*(B;\sq)[c_{2i,j}^2: 1\le 2i\le n_j, 1\le j\le \ell].
    \end{equation}

    By Remark~\ref{remark alternative presentation of cohom of partial flag bundles}, the elements $g_1,\ldots,g_n$ form a regular sequence in $\mathcal S$. Furthermore, we have
    $\sq g_{2i}\equiv g_{2i+1}\pmod{g_1}$. 
    Now we must show that $g_{2i}^2$ is not a zero-divisor in $H^*(B;\sq)[\{c_{2i,j}^2\}]/\langle g_2^2, \ldots, g_{2i-2}^2 \rangle $ in order to apply Lemma~\ref{lemma on DGA}(2)(b). 
    
    Indeed, this follows from the following argument. First, observe that
    $f_2^2,\ldots,f_{2m}^2$ form a regular sequence in
    $\mathbb Z/2[\{c_{2i,j}^2\}]$, where $f_{2k}^2$ denotes the $8k$-component of $\prod_{j}(1+\sum_ic_{2i,j}^2)$. Consequently,
    $f_2^2,\ldots,f_{2m}^2$ also form a regular sequence in
    $H^*(B;\sq)[\{c_{2i,j}^2\}]$. It follows that
    $h_{2k}^2=f_{2k}^2+c_{2k}(\omega)^2$, for $k=1,\ldots,m$, form a
    regular sequence in $H^*(B;\sq)[\{c_{2i,j}^2\}]$, by Lemma~\ref{regularity and torsion free}(1). Finally, by an
    argument analogous to that in Remark~\ref{remark alternative presentation of cohom of partial flag bundles}, we conclude that
    $g_2^2,\ldots,g_{2m}^2$ form a regular sequence in
    $H^*(B;\sq)[\{c_{2i,j}^2\}]$.

    Thus, iterated application of Lemma~\ref{lemma on DGA}(2)(b) provides the desired conclusion.
\end{proof}

The following result extends Proposition~3.3 of \cite{KKO2}, and its proof follows a similar line of argument. 
\begin{theorem}\label{Thm sq cohom of partial flag bundle}
    We adopt the notation and conventions of Notation~\ref{notations related to nu}. Suppose that $\omega$ admits a trivial bundle summand of rank $\mathcal N^{\boldsymbol{\nu}}_\odd-1$.
    If $n$ is even and $\mathcal N_\odd^{\boldsymbol{\nu}}>1$, further assume that $c_1(\omega)=0$.
    Let $\mathcal N:=\lfloor (\mathcal N^{\boldsymbol{\nu}}_\odd-1)/2\rfloor.$  Then the $\sq$-cohomology algebra of $\mathbb CG(\boldsymbol{\nu})(\omega)$ is given by
    \[
    H^*(\mathbb CG(\boldsymbol{\nu})(\omega);\sq)\cong
    \begin{cases}
        \Re, & \text{if }\mathcal N^{\boldsymbol{\nu}}_\odd\le 1,\\
        \Re\otimes\Lambda_{\mathbb Z/2} \big(\{\vartheta_i: 1\le i\le \mathcal N\}\big), & \text{if } \mathcal N^{\boldsymbol{\nu}}_\odd> 1,\text{ $n$ is odd,}\\
        \Re\otimes \Lambda_{\mathbb Z/2} \big(\{\vartheta_i: 1\le i\le \mathcal N+1\}\big), & \text{if }\mathcal N^{\boldsymbol{\nu}}_\odd>1,\text{ $n$ is even,}
    \end{cases}
    \]
 where
    \[
    \Re=H^*(B;\sq)[c_{2i,j}^2 :  1\le 2i \le n_i,\; 1\le j \le \ell ]\big/\langle h_{2t}^2 :  1\le t\le \lfloor \boldsymbol{\nu}/2\rfloor\rangle,
    \]provided $h_{2t}^2= c_{2t}(\omega)^2 + \sum_{i_1+\cdots i_\ell=t} c_{2i_1,1}^2\cdots c_{2i_\ell, \ell}^2$,
     $\deg(\vartheta_i)=8(\lfloor \boldsymbol{\nu}/2\rfloor+i)-2$ for $i=1, \ldots, \mathcal N$, $\deg(\vartheta_{\mathcal N+1})=2n-2\equiv 2\pmod 4,$ and $\Lambda_{\mathbb Z/2}(S)$ denotes the exterior algebra generated by the elements in the set $S$ over $\mathbb Z/2$.
\end{theorem}

\begin{proof}
    Recall the presentation of the cohomology algebra of $\mathbb CG(\boldsymbol{\nu})(\omega)$ given in Theorem~\ref{cohomology of partial flag bundle}. By Lemma~\ref{regularity and torsion free}(1), the relations $h_1,\ldots,h_n$ in \eqref{cohom presentation of flag bundles} form a regular sequence. Moreover, since the quotient by these relations is torsion-free over $\mathbb Z$ and the relations are homogeneous of positive degree,
    the successive quotients are also torsion-free. Consequently, multiplication by each $h_i$ in the successive quotients remains injective in $\mathbb Z/2$-coefficients, and hence the mod 2 reductions of $h_1,\ldots,h_n$ form a regular sequence. The relations $h_{2t}^2$ appearing in the statement are precisely the squares of the corresponding relations $h_{2t}$, since any monomial involving at least one $c_{i,j}^2$ with $i$ odd is a $\sq$-boundary. 

    Proposition~\ref{sq cohom alg of partial flag bundle with N le 1} settles the case $\mathcal N^{\boldsymbol{\nu}}_\odd\leq 1$. Thus, it remains only to consider the cases for $\mathcal N^{\boldsymbol{\nu}}_\odd>1$. In these cases, we apply Lemma~\ref{lemma sq cohom of mod 2m+1 relations} and adopt the notation and conventions introduced therein. The proposition determines the $\sq$-cohomology of $$\mathcal S':=\mathcal S/\langle g_i:1\leq i\leq t_0\rangle,$$ where $t_0:=n-\mathcal N^{\boldsymbol{\nu}}_{\odd}+1$. Therefore, in view of Remark~\ref{remark alternative presentation of cohom of partial flag bundles}, it is enough to compute the $\sq$-cohomology as $\mathbb Z_2$-module of $\mathcal S'\big/ \langle  h_{t_0+1}, \ldots, h_{n}
    \rangle.$ We first establish the desired isomorphism at the level of $\mathbb Z/2$-modules.
    
    Note that $n-\mathcal N^{\boldsymbol{\nu}}_{\odd}=2m,$ where $n_j=2m_j+\epsilon_j, \epsilon_j\in \{0,1\}, $ and $m=\sum_{j=1}^\ell m_j=\lfloor \boldsymbol{\nu}/2 \rfloor.$

    \vspace{.1in}
    \noindent\textbf{Case-1.} Assume that $\mathcal N^{\boldsymbol{\nu}}_{\odd}>1$ and $n$ is odd. We proceed iteratively by taking successive quotients of $\mathcal S'$ by $\langle h_{2i},h_{2i+1}\rangle$ for $i=m+1,\ldots,m+\mathcal N,\mathcal N=(\mathcal N^{\boldsymbol{\nu}}_{\odd}-1)/2.$

    Since $\omega$ has a trivial bundle summand of rank at least $\mathcal N^{\boldsymbol{\nu}}_{\odd}-1$, we have $c_t(\omega)=0$ for $t=2m+2,\ldots,n$. Hence, for these last $\mathcal N^{\boldsymbol{\nu}}_{\odd}-1$ relations, the terms involving the Chern classes of $\omega$ vanish, and the relations take the same form as those for $\mathbb CG(\boldsymbol{\nu})$. Precisely, 
    \begin{equation}\label{hi with ci(w)=0}
        h_t=\sum_{\substack{i_1+\cdots+i_\ell=t\\0\leq i_j\leq n_j}} c_{i_1,1}\cdots c_{i_\ell,\ell}, \qquad t=2m+2,\ldots,n. 
    \end{equation}
    Consequently, since we are working modulo $g_1=h_1$, we have $\sq h_{2i}=c_1(\omega)h_{2i}+h_{2i+1}$ for $i=m+1,\ldots,m+ \mathcal N$. Thus we have the equality of the ideals $\langle h_{2i}, h_{2i+1}\rangle=\langle h_{2i}, \sq h_{2i}\rangle.$

    Note that, for $i>m$, every monomial appearing in $h_{2i}$ as given in \eqref{hi with ci(w)=0} contains at least one factor $c_{n_j,j}$ with $n_j$ odd. Thus each monomial in $h_{2i}^2$ is a $\sq$-boundary, using the fact 
    \begin{equation}\label{sq boundary}
        \sq(c_{2i,j}c_{2i+1,j})= c_{2i+1,j}^2\quad\text{for }1\le 2i+1\le n_j, 1\le j \le \ell.
    \end{equation} 
    Consequently, there exists an element $\vartheta_i$ such that $\sq\vartheta_i=h_{2i}^2.$ Moreover, $\deg\vartheta_i=8i-2$. Now applying  Lemma~\ref{lemma on DGA}(2)(a) iteratively, we obtain the desired isomorphism of $\mathbb Z/2$-modules.

    \vspace{.1in}
    \noindent\textbf{Case-2.} Assume that $\mathcal N^{\boldsymbol{\nu}}_{\odd}>1$ and $n$ is even. Proceeding as in Case~1, we obtain 
    \[ H^*\left(\mathcal S'/\langle h_i:i=2m+2,\ldots,n-1\rangle;\sq\right) = \Re\otimes \Lambda_{\mathbb Z/2} \big(\{\vartheta_i:1\le i\le\mathcal N\}\big) .
    \] 
    It remains only to quotient by $h_n$. Since $c_n(\omega)=0,$ we have $h_{n}=c_{n_1,1}\cdots c_{n_\ell, \ell}.$ Using the hypothesis $\mathcal N^{\boldsymbol{\nu}}_\odd>1$, without loss of generality  assume that $n_1$ is odd.  Let 
    \begin{equation}\label{vN+1 dfn}
        \vartheta_{\mathcal N+1}:= c_{n_1-1,1}\prod _{j=2}^\ell c_{n_j,j}.
    \end{equation}
    Observe that $\sq \vartheta_{\mathcal N+1}= h_n$ in $H^*\left(\mathcal S'/\langle h_i:i=2m+2,\ldots,n-1\rangle;\sq\right),$ since $c_1(\omega)=0$ in this case. Now by applying Lemma~\ref{lemma on DGA}(1), one obtains the isomorphism in the statement of $\mathbb Z/2$-modules.

    Now it only remains to show that the obtained $\mathbb Z/2$-module isomorphism is in fact an algebra isomorphism. A similar approach to the proof of Proposition~\ref{sq cohom of CG(nu)} shows that $\Re$ is a subalgebra of $H^*(\mathbb CG(\boldsymbol{\nu})(\omega);\sq).$ Thus, we only need to show that $\vartheta_i^2=0$ in the $\sq$-cohomology for all $i$. In the construction  of $\vartheta_i$ for $i=1, \ldots, \mathcal N,$ using \eqref{sq boundary}, we note that each monomial in $\vartheta_i$ contains $c_{n_j,j}$ for some $j$ with $n_j$ odd. Thus, again by a similar usage of \eqref{sq boundary}, one shows that $\vartheta_i^2=0.$ For $\vartheta_{\mathcal N+1}$, in \eqref{vN+1 dfn},  note that the product $\prod_{j=2}^\ell c_{n_j,j}$ contains at least one $c_{n_j,j}$ with $n_j$ odd, since the total degree of the product is  $2\pmod{4}$. Hence, $\vartheta_{\mathcal N+1}^2$ is also a $\sq$-boundary.
    This completes the proof.
\end{proof}

\begin{remark}
    \begin{enumerate}
        \item Note that the assumption in Theorem~\ref{Thm sq cohom of partial flag bundle} that $\omega$ admits a trivial subbundle of rank $\mathcal N_\odd^{\boldsymbol{\nu}}-1$ can be relaxed to the vanishing of its $\mathcal N_\odd^{\boldsymbol{\nu}}-1$ highest Chern classes. The theorem continues to hold under this weaker assumption.
        \item For any complex vector bundle $\omega$, the bundles
        $\omega\oplus\bar{\omega}\oplus\varepsilon_{\mathbb C}^N$, for $N>\mathcal N_{\odd}^{\boldsymbol{\nu}}$,
        satisfy the hypotheses of Theorem~\ref{Thm sq cohom of partial flag bundle}.
        \item The additional observation from Theorem~\ref{Thm sq cohom of partial flag bundle} that $\vartheta_i^2=0$ in $\sq$-cohomology allows us to replace the $\Delta$-system by $\Lambda_{\mathbb Z/2}$ in Proposition~\ref{sq cohom of CG(nu)}. Consequently, this upgrades the description of $H^*(\mathbb CG(\boldsymbol{\nu});\sq)$ from that of an $\Re$-module, with basis consisting of square-free monomials in the $\vartheta_i$, to that of a $\mathbb Z/2$-algebra.
    \end{enumerate}
\end{remark}

\subsection{$\sq$-cohomology of $\mathbb{H}G(\boldsymbol{\nu})(\omega)$}

Recall the cohomology presentation \eqref{cohom algebra of quaternionic partial flag bundles} of the quaternionic partial flag bundle $\mathbb{H}G(\boldsymbol{\nu})(\omega)$ associated to a quaternionic vector bundle $\omega$ over $B$. In particular, the mod-$2$ cohomology algebra of the fibre $\mathbb{H}G(\boldsymbol{\nu})$ is concentrated in degrees divisible by $4$. Since the differential $\sq$ raises degree by $2$, it follows that $\sq$ vanishes on $H^*(\mathbb{H}G(\boldsymbol{\nu});\mathbb{Z}/2)$. Consequently, we have an isomorphism of $\mathbb{Z}/2$-algebras
\begin{equation}
    H^*(\mathbb{H}G(\boldsymbol{\nu});\sq)
    \cong
    H^*(\mathbb{H}G(\boldsymbol{\nu});\mathbb{Z}/2).
\end{equation}

More generally, if $H^*(B;\mathbb{Z}/2)$ is concentrated in degrees divisible by $4$, then the cohomology presentation \eqref{cohom algebra of quaternionic partial flag bundles} implies that $H^*(\mathbb{H}G(\boldsymbol{\nu})(\omega);\mathbb{Z}/2)$ is also concentrated in degrees divisible by $4$. Hence, $\sq$ vanishes on the mod-$2$ cohomology of the total space as well. We therefore obtain the following proposition.

\begin{proposition}\label{sq cohom of quaternionic partial flag bundle}
Let $\omega$ be a quaternionic vector bundle over a finite CW complex $B$ such that $H^*(B;\mathbb{Z}/2)$ is concentrated in degrees divisible by $4$. Then there is an isomorphism of $\mathbb{Z}/2$-algebras
\[
    H^*(\mathbb{H}G(\boldsymbol{\nu})(\omega);\sq)
    \cong
    H^*(\mathbb{H}G(\boldsymbol{\nu})(\omega);\mathbb{Z}/2).
\]
\end{proposition}

\subsection{$\sq$-even spaces}
Now, let us introduce a class of spaces that, in a certain sense, generalizes the singleton space in our context. This will be useful in our later discussions.

\begin{definition}\label{point like}
A topological space is said to be \textbf{$\sq$-even} if it is homotopy equivalent to a finite CW complex whose cells are only in even dimensions and its $\sq$-cohomology is concentrated in $4i$-degrees.
\end{definition}

 The one-point space is the most immediate example; further examples are given below.
\begin{enumerate}
    \item complex partial flag manifolds $\mathbb{C}G({\boldsymbol{\nu}})$, where ${\boldsymbol{\nu}}$ contains at most one odd integer,
    \item all quaternionic partial flag manifolds,
    \item a complex partial flag bundle $\mathbb{C}G({\boldsymbol{\nu}})(\omega)$, where ${\boldsymbol{\nu}}$ contains at most one odd integer, associated to a complex vector bundle $\omega$ over any $\sq$-even space, and
    \item a quaternionic partial flag bundles $\mathbb HG({\boldsymbol{\nu}})(\omega)$ for a quaternionic vector bundle $\omega$ over a $\sq$-even space.
    \item Nevertheless, finite products and wedge sums of such spaces provide us with many further examples, illustrating their abundance.
\end{enumerate}

We make the following remark.
\begin{remark}\label{collapse of sq point space}
    Note that the AHSS for $KO$-theory of a $\sq$-even space $X$ collapses at $E_3$-page. Indeed, by Proposition~\ref{first nonzero dr}, a first non-trivial differential $d_r$ with $r\ge 3$ assures existence of $x\in E^{p,0}_r$ with $0\neq \eta x \in E^{p,-1}_3\cong H^p(X;\sq)$ and $0\neq d_rx\in E_{r}^{p+r,1-r}\cong H^{p+r}(X;\sq)$. This is a contradiction, since $r\equiv2 \pmod 8$ and, consequently, one of $p$ and $p+r$ is nonzero modulo $4$ .
\end{remark}

\section{$KO$-theory of associated complex partial flag bundles}\label{sec:KO}

In this section, we study the $KO$-theory of various  complex and quaternionic partial flag bundles associated to vector bundles over suitable base spaces.  

\subsection{$KO$-theory of $\mathbb CG(\boldsymbol{\nu})(\omega)$}
We begin with the following lemma.

\begin{lemma}\label{j^* epimorphic}
Let $\omega$ be a complex vector bundle of rank $n$ over a base space
$B$, and let $\boldsymbol{\nu}=(n_1,\ldots,n_\ell)$ be a partition
of $n$. Then, for a sufficiently large natural number $N$, there exists an
embedding
\[
    \jmath\colon \mathbb{C}G(\boldsymbol{\nu})(\omega)
    \hookrightarrow B\times\mathbb{C}G(\boldsymbol{\nu}^+), \quad \text{where }\boldsymbol{\nu}^+=(n_1, \ldots, n_{\ell-1}, n_\ell-n+N),
\]
such that the induced homomorphism in $\sq$-cohomology
\[
    \jmath^*\colon
    H^*(B\times\mathbb{C}G(\boldsymbol{\nu}^+);\sq)
    \longrightarrow
    H^*(\mathbb{C}G(\boldsymbol{\nu})(\omega);\sq)
\]
is surjective onto the submodule $\Re$, where
$\Re$ is as in Theorem~\ref{Thm sq cohom of partial flag bundle}.
\end{lemma}

\begin{proof}
Choose $N>n$ sufficiently large so that $\omega$ embeds as a
subbundle of the trivial bundle $\varepsilon_{\mathbb C}^N$ over $B$.
This embedding induces
\[
    \jmath\colon
    \mathbb{C}G(\boldsymbol{\nu})(\omega)
    \hookrightarrow
    \mathbb{C}G(\boldsymbol{\nu}^+)(\varepsilon_{\mathbb C}^N)
    \cong B\times\mathbb{C}G(\boldsymbol{\nu}^+).
\]
By naturality, the canonical bundles over
$B\times\mathbb{C}G(\boldsymbol{\nu}^+)$ of ranks $n_1, \ldots, n_{\ell-1}$ pull back to the
 canonical bundles $\gamma_1, \ldots, \gamma_{\ell-1}$ over
$\mathbb{C}G(\boldsymbol{\nu})(\omega)$ respectively, while the canonical vector bundle of rank $n_\ell -n+N$ over $B\times\mathbb{C}G(\boldsymbol{\nu}^+)$ pull back to the vector bundle $\gamma_\ell\oplus \omega^\perp$. Hence, by using the naturality of Chern classes and the presentation of $\sq$-cohomology in Theorem~\ref{Thm sq cohom of partial flag bundle}, one observes that the induced homomorphism
\[
    \jmath^*\colon
    H^*(B\times\mathbb{C}G(\boldsymbol{\nu}^+);\sq)
    \longrightarrow
    H^*(\mathbb{C}G(\boldsymbol{\nu})(\omega);\sq)
\]
is surjective.  This completes the proof.
\end{proof}

\begin{proposition}
\label{AHSS for CG(nu)(omega) with at most one odd in nu}
Let $\omega$ be a complex vector bundle of rank $n$ over a finite CW complex $B$ with cells only in even dimensions and the AHSS for $KO^*(B)$ collapsing at the $E_3$-page. Let $\boldsymbol{\nu}$ be a partition of $n$ such that the number of odd parts $\mathcal N^{\boldsymbol{\nu}}_\odd\le 1.$

\noindent
Then the AHSS for $KO$-theory of $\mathbb{C}G(\boldsymbol{\nu})(\omega)$ collapses at the $E_3$-page.
\end{proposition}

\begin{proof} We proceed by continuing the proof of Lemma~\ref{j^* epimorphic}. Using Proposition~\ref{sq cohom alg of partial flag bundle with N le 1}, we have $H^*(\mathbb CG(\boldsymbol{\nu})(\omega);\sq)\cong \Re$ as graded $\mathbb Z/2$-modules. 
Applying the first part of Proposition~\ref{first nonzero dr}, it follows that the induced map in AHSS:
\[
    \jmath^*:E^{*,-1}_3(B\times \mathbb CG(\boldsymbol{\nu}^+))\twoheadrightarrow E^{*,-1}_3(\mathbb CG(\boldsymbol{\nu})(\omega))\quad \text{is  surjective.}
\]

Let $d_r$ be the possible first non-trivial differential for $r\ge 3$ in AHSS for $KO^*(\mathbb CG(\boldsymbol{\nu})(\omega))$.

Since the AHSS for the $KO$-theory of both $B$ and $\mathbb CG(\boldsymbol{\nu}^+)$ (see \cite{KKO2}) collapses at the $E_3$-page, the same holds for their product $B\times \mathbb CG(\boldsymbol{\nu}^+)$. Therefore,
\[
d_r^{*,-1}=0 \quad \text{on } E^{*,-1}_r(B\times \mathbb CG(\boldsymbol{\nu}^+)) \text{ for $r\ge3$}.
\]
By surjectivity of $\jmath ^*$, this implies that the differentials
\[
d_r^{*,-1}:E^{*,-1}_r(\mathbb CG(\boldsymbol{\nu})(\omega))\longrightarrow E^{*+r,-r}_r(\mathbb CG(\boldsymbol{\nu})(\omega))
\]
also vanish. Now, by applying Corollary~\ref{d*,-1=0 implies AHSS collapse}, it follows that the AHSS for $KO^*(\mathbb CG(\boldsymbol{\nu})(\omega))$ collapses at $E_3$-page. 
\end{proof}

We now turn to the collapse of the AHSS for $KO^*(\mathbb{C}G(\boldsymbol{\nu})(\omega))$ when $\mathcal{N}^{\boldsymbol{\nu}}_{\odd}>1$, where $\mathcal{N}^{\boldsymbol{\nu}}_{\odd}$ denotes the number of odd entries in $\boldsymbol{\nu}$. In this context, we prove the following theorem by adapting the approach of Proposition~3.8 in \cite{KKO2}. For the Theorem~\ref{AHSS collapse for associated partial flag of w+l}, we need the following proposition.

\begin{proposition}\label{AHSS collapse for associated Grassmannian bundle of w+l}
    Let $\omega$ be complex vector bundle of rank $n$, admitting a trivial line bundle summand, over a $\sq$-even space. If $(n_1,n_2)=(\odd, \odd),$ assume that the first Chern class $c_1(\omega)=0.$ Then for any $1\le n_1\le n$, the AHSS for $KO$-theory of the Grassmannian bundle $\mathbb CG(n_1, n_2)(\omega)$, where $n_2=n-n_1$,  collapses at $E_3$-page.
\end{proposition}
\begin{proof}
    The proof for the  case when $(n_1,n_2)\neq(\odd, \odd)$ follows from Proposition \ref{AHSS for CG(nu)(omega) with at most one odd in nu}.
    Thus, it is sufficient to consider the case when $(n_1,n_2)=(\odd, \odd)$. In this case, using Theorem \ref{Thm sq cohom of partial flag bundle}, the $\sq$-cohomology is given by
    \begin{equation}
        H^*(\mathbb CG(n_1, n_2)(\omega);\sq)\cong \Re\oplus\vartheta_0\Re,
    \end{equation}
    where $\deg\vartheta_0=2n-2\equiv 2\pmod4.$ Note that, for every nonzero element $x\in\Re$, we have $\deg x\equiv 2\pmod 4,$ since $B$ is $\sq$-even space. As a consequence, each nonzero element in the component $\vartheta_0\Re$ has degree $2\pmod 4$.

    Recall that, for the generator $\eta$ of $KO^*(\{*\})$ of degree $-1$, the multiplication maps
    \begin{align}
        &\eta: E^{*,q}_3\longrightarrow E^{*,q-1 }_3 \text{ is an epimorphism, when }q\equiv 0 \pmod 8 \text{ and}\label{vertheta_Z}\\
        &\eta: E^{*,q}_3\longrightarrow E^{*, q-1}_3 \text{ is a monomorphism, when }q\equiv -1\pmod 8.\label{eta mono}
    \end{align}
    Choose $\vartheta_{\mathbb Z}\in E^{*, 0}_3$ such that $\eta\vartheta_{\mathbb Z}=\vartheta_0$, using \eqref{vertheta_Z}. Let $d_r$ be the first nontrivial differential for $r\ge 3$ in the AHSS of $KO^*(\mathbb CG(n_1, n_2)(\omega)).$
    
    Now note that the degree of $d_{r}(\vartheta_{\mathbb Z})\equiv 0 \pmod 4$, since $\vartheta_{\mathbb Z}\in E^{4(p+q)+2, 0}_r$ as $\eta \vartheta_{\mathbb Z}=\vartheta_0=c_{2p}\bar c_{2q+1}\in E^{4(p+q)+2, -1}_r$, and $r\equiv2 \pmod8$ using Proposition \ref{first nonzero dr}. Together with the identification $H^{p}(X;\sq)\cong E^{p,-1}_3(X)$ for any CW complex $X$ with only even dimensional cells, this implies that $d_{r}(\vartheta_{\mathbb Z})\in  \Re $.  

    On the other hand, the induced map in $\sq$-cohomology by the natural embedding $\iota: \mathbb CG(n_1-1, n_2)(\omega^-)\hookrightarrow \mathbb CG(n_1, n_2)(\omega)$, where $\omega=\omega^-\oplus \varepsilon_{\mathbb C}$, is a monomorphism when restricted to $\Re.$  In fact, $$\iota^*|_{\Re}: \Re\to \Re\cong H^*(\mathbb CG(n_1-1, n_2)(\omega^-);\sq)$$ is an isomorphism. Since the AHSS for $KO^*(\mathbb CG(n_1-1, n_2)(\omega^-))$ collapses at $E_3$-page,  using the naturality of AHSS, one concludes that any differential $d_r^{*,0}$ landing in $\Re$ must vanishes. Consequently, it follows that $d_r(\vartheta_0)=d_r(\eta \vartheta_\mathbb Z)=d_r(\eta)\vartheta_\mathbb Z+\eta d_r(\vartheta_\mathbb Z)=0$. Since any differential $d_r^{*,-1}$ vanish on $\Re$, they also vanish on $\vartheta_0 \Re$ using Leibniz rule. Thus, it follows that $d_r(\vartheta_\mathbb Z)=0\in \Re.$ This implies that $d_r^{*,-1}=0$ in the AHSS, which is a contradiction by Corollary~\ref{d*,-1=0 implies AHSS collapse}. Therefore, the AHSS for $KO$-theory of $\mathbb CG(n_1, n_2)(\omega)$ collapses at $E_3$-page. This completes the proof.
\end{proof}

\begin{theorem}\label{AHSS collapse for associated partial flag of w+l}
    Let $\omega$ be a complex vector bundle of rank $n$ over a $\sq$-even space $B$, admitting a trivial bundle summand of rank $\mathcal N$. Then, for any associated complex partial flag bundle $\mathbb{C}G(\boldsymbol{\nu})(\omega)$ such that $\boldsymbol{\nu}$ has at most $\mathcal N+1$ odd entries, the AHSS for $KO$-theory collapses at the $E_3$-page. If $n$ is even and $\mathcal N>0$, we additionally assume that $c_1(\omega)=0$. Consequently, in view of Remark~\ref{AHSS collapse implies KO groups} and Theorem~\ref{Thm sq cohom of partial flag bundle}, the $KO$-groups of $\mathbb{C}G(\boldsymbol{\nu})(\omega)$ are determined.
\end{theorem}

\begin{proof}
    Let us use the notation $a^k$ to denote a sequence consisting of $k$ consecutive repetitions of the entry $a$.

    For $k\geq 1$, set $X_k:=\mathbb CG(1^k)(\varepsilon_{\mathbb C}^k) \cong B\times\mathbb CG(1^k)$ and $Y_k:=\mathbb CG(\boldsymbol{\nu}\cup 1^k)
    (\omega\oplus\varepsilon_{\mathbb C}^k)$.
    Let $\alpha_k\colon X_k\hookrightarrow X_{k+1}$ and
    $\beta_k\colon Y_k\hookrightarrow Y_{k+1}$ denote the natural embeddings. We define 
\[
X:=\varinjlim_k X_k,\qquad Y:=\varinjlim_k Y_k.
\]
Thus $X\cong B\times\mathbb CG(1^\infty)$ and
$Y\cong\mathbb CG(\boldsymbol{\nu}\cup 1^\infty)
(\omega\oplus\varepsilon_{\mathbb C}^\infty)$, where the
infinite-dimensional spaces are understood as the appropriate
direct limits.

The natural embeddings
$\mu_k\colon X_k\times_B Y_k\to Y_{2k}$, for $k\ge1$, induce a map
\[
\mu\colon X\times_B Y\longrightarrow Y.
\]
Since $X\cong B\times\mathbb CG(1^\infty)$, we have
$X\times_B Y\cong\mathbb CG(1^\infty)\times Y$. Thus, we may
equivalently regard $\mu$ as a map
$\mu\colon\mathbb CG(1^\infty)\times Y\to Y$.

Note that there are two infinite families of complex line bundles over $Y$ (codomain of $\mu$), each corresponding to an infinite sequence of line bundles associated with one of the two factors of $CG(1^\infty)\times Y$.
Let us consider the generators $s_i$ and $t_i$ of $H^*(Y;\mathbb Z)$ corresponding to the the first Chern classes of the the two families of canonical complex line bundles over $Y$.
Then we have 
\[
H^*(Y;\mathbb Z)\cong H^*(B;\mathbb Z)[\{c_{i,j}: 1\le i\le n_i, 1\le j\le \ell\}\cup \{s_i,t_i\}]\big/\langle \tilde h_k: k=1,2,\ldots\rangle, 
\]
where  $\tilde h_k:= \sum _{p+q=k} f_p\sigma_q$, provided $\sigma_q$ denote the $j$-th elementary symmetric polynomial in $\{s_i\}\cup\{t_i\}$ and $f_p=\sum_{a_1+\cdots+a_\ell=p} c_{a_1,1}\cdots c_{a_\ell, \ell}.$
As a consequence of Theorem~\ref{Thm sq cohom of partial flag bundle}, one obtains the following:
\[
H^*(\mathbb CG(1^\infty);\sq)\cong \Lambda_{\mathbb Z/2}(\{\theta_i: i=1,2, \ldots\})\text{ and }
H^*(Y;\sq)\cong \Re \otimes \Lambda_{\mathbb Z/2} (\{\widetilde \vartheta_i: i=1,2, \ldots\}),
\]where $\Re $ is as defined in Theorem~\ref{Thm sq cohom of partial flag bundle}
and the degrees of $\theta_i,\vartheta_i$ are given by
\[
\deg \theta_i=8i-2\quad \text{and} \quad \deg \widetilde\vartheta_i=8(m+i)-2\quad \text{where }m:=\lfloor\boldsymbol{\nu}/2\rfloor=\sum_{i=1}^\ell \lfloor n_i/2\rfloor.
\]

Using the naturality of Chern classes, the map $\mu^*$ satisfies
\begin{equation}\label{mu* on generators in cohom}
    \begin{aligned}
\mu^*(b)&=1\otimes b,\quad\forall  b\in H^*(B;\mathbb Z_2),\\
\mu^*(c_{i,j})&=1\otimes c_{i,j},\quad 1\le i \le n_i, 1\le j \le \ell, \\
\mu^*(s_i)
&=s_i\otimes 1,\quad i=1,2, \ldots\quad\text{and}\\
\mu^*(t_j)
&=1\otimes t_j, \quad j=1,2,\ldots.
\end{aligned}
\end{equation}
Now following some straightforward computations (see \cite[page~6]{KKO1}), together with the use of \eqref{mu* on generators in cohom} and the expressions of $\widetilde \vartheta_i$ and $\theta_i$ in terms of mod-2 reduced Chern classes, we observe that
\begin{equation}\label{mu forcing vartheta to belong B part}
    \mu^*(c_{2i,j}^2)=1\otimes c_{2i,j}^2\quad \text{and } \quad \mu ^*(\widetilde\vartheta_i)=\theta_{m+i}\otimes 1+1\otimes \widetilde\vartheta_i.
\end{equation}
These identities are analogous to those used in the proof
of Proposition~3.8 of \cite{KKO2}.

Now, we claim that if $\mu^*(y)=1\otimes y$ for some $y\in H^*(Y;\sq)$, then $y\in\Re$. To prove the claim, let $y\in H^*(Y;\sq)$ such that $\mu^*(y)=1\otimes y \in H^*(\mathbb CG(1^\infty)\times Y;\sq)$. First note that $y\in H^*(Y;\sq)\cong\Re\otimes\Lambda_{\mathbb Z/2}(\{\widetilde\vartheta_i\})$ can be written as
\[
y=\sum_{I} b_I\,\widetilde\vartheta^{\,I},\qquad b_I\in\Re,
\]
where $I$ runs over finite subsets of $\mathbb N$ and $\widetilde\vartheta^{\,I}:=\prod_{i\in I}\widetilde\vartheta_i$. Similarly, $\theta^{J}:=\prod_{j\in J}\theta_j$, which form a $\mathbb Z_2$-basis of $H^*(\mathbb CG(1^\infty);\sq)$. Using \eqref{mu forcing vartheta to belong B part}, we have 
\[
\mu^*(y)=\sum_{I}\ \sum_{J\subseteq I}
\theta^{\,J+m}\otimes b_I\,\widetilde\vartheta^{\,I\setminus J},
\]
where $J+m:=\{j+m : j\in J\}$.  For a  pair $(J,K)$ of disjoint finite subsets of $\mathbb N$, the term $\theta^{J+m}\otimes(\,-\,)\widetilde\vartheta^{K}$ arises in $\mu^*(y)$ only from $I=J\sqcup K$, and its coefficient is $b_{J\sqcup K}$. Consequently
\[
\mu^*(y)=\sum_{(J,K)
\;:\; J\cap K=\emptyset}\theta^{J+m}\otimes b_{J\sqcup K}\,\widetilde\vartheta^{K}.
\]
On the other hand, $\mu^*(y)=1\otimes y=\sum_K 1\otimes b_K\widetilde\vartheta^{K}$ involves only $J=\emptyset$. Comparing coefficients of the linearly independent elements $\theta^{J+m}\otimes\widetilde\vartheta^{K}$, we get $b_{J\sqcup K}=0$ whenever $J\neq\emptyset$. Taking $K=\emptyset$ and $J=I$ gives $b_I=0$ for every nonempty $I$. Therefore $y=b_\emptyset\in\Re$, and it proves the claim.

Suppose that $d_r$ is the first nonzero differential in the AHSS,
with $r\geq 3$. Applying Proposition~\ref{first nonzero dr}, we have $r\equiv2 \pmod 8.$  We aim to show that
$d_r\widetilde{\vartheta}_j=0$ for every $j$ in the AHSS for
$KO^*(Y)$. For a contradiction, suppose that
$d_r\widetilde{\vartheta}_i\neq 0$ for some $i$, and choose
$\widetilde{\vartheta}_i$ of minimal degree with this property.
By Lemma~\ref{mu(dr y)} and
\eqref{mu forcing vartheta to belong B part}, we obtain
$\mu^*(d_r\widetilde{\vartheta}_i)
=1\otimes d_r\widetilde{\vartheta}_i$.
Consequently, using the surjectivity of $\eta: E^{*,0}_3\to E^{*,-1}_3,$  there exist some $\widetilde{\vartheta}_{i,0}$ such that
$\eta\widetilde{\vartheta}_{i,0}=\widetilde{\vartheta}_i$. Consequently, it follows that
$\mu^*(d_r\widetilde{\vartheta}_{i,0})
=1\otimes d_r\widetilde{\vartheta}_{i,0}$.
Thus, by the preceding claim that
$d_r\widetilde{\vartheta}_{i,0}\in\Re$.
We now show that
$d_r\widetilde{\vartheta}_{i,0}=0$.

After relabeling, we may assume that the odd entries of
$\boldsymbol{\nu}$ are followed by the even entries. Consider the natural embedding
$\iota\colon
\mathbb{C}G(\boldsymbol{\nu}_{\mathrm{ev}})(\omega^-)
\hookrightarrow
\mathbb{C}G(\boldsymbol{\nu})(\omega)$, where
$\omega=\omega^-\oplus
\varepsilon_{\mathbb C}^{\mathcal N}$ and
$\boldsymbol{\nu}_{\mathrm{ev}}
=(n_1,2\lfloor n_2/2\rfloor,
2\lfloor n_3/2\rfloor,\ldots,
2\lfloor n_\ell/2\rfloor)$.
There is also a natural embedding
$\psi\colon
\mathbb{C}G(\boldsymbol{\nu})(\omega)
\hookrightarrow
\mathbb{C}G(\boldsymbol{\nu}\cup 1^\infty)=Y$.
Note that the induced pullback
$(\psi\circ\iota)^*$ is injective on the $\Re$-part of
$\sq$-cohomology of $Y$.

Using Proposition \ref{AHSS for CG(nu)(omega) with at most one odd in nu}, the AHSS for
$KO^*(\mathbb{C}G(\boldsymbol{\nu}_{\mathrm{ev}})(\omega^-))$
collapses at the $E_3$-page. Now using the naturality of the AHSS and the injectivity of $(\psi\circ\iota)^*$ on the $\Re$-part, we have that every differential in $E_r(Y)$ landing in $\Re$ vanishes.
This together with Lemma~\ref{j^* epimorphic} implies that
\begin{equation}\label{survive}
    \Re\text{-part of $H^*(Y;\sq)$ survives to $E_\infty$-page.}
\end{equation}

In particular, since
$d_r\widetilde{\vartheta}_{i,0}\in\Re$, we conclude that
$d_r\widetilde{\vartheta}_{i,0}=0$. Thus, it follows
that
$d_r\widetilde{\vartheta}_i
=\eta(d_r\widetilde{\vartheta}_{i,0})=0$,
contradicting our assumption. Hence
$d_r\widetilde{\vartheta}_j=0$ for every $j\in\mathbb N$.

Now, for the natural embedding $\psi: \mathbb CG(\boldsymbol{\nu})(\omega)\hookrightarrow Y$, we have $\psi^*(c_{i,j})=c_{i,j}, \psi^*(s_i)=0$ and $\psi^*(t_i)=0.$ This implies that $\psi^*(\widetilde\vartheta_j)=\vartheta_j$ for $1\le j \le \mathcal N$ and $\psi^*(\widetilde \vartheta_j)=0$ for all $j>\mathcal N$, where $\mathcal N:=\lfloor (n-2m-1)/2\rfloor$. Hence, by the naturality of AHSS, it is ensured that $d_r(\vartheta_j)=0$ for all $j$ in the AHSS for $KO^*(\mathbb CG(\boldsymbol{\nu})(\omega))$. 
Moreover, any differential on $\Re$ vanishes, using the Lemma~\ref{j^* epimorphic} and the naturality of AHSS.
Then, all the differentials $d^{*,-1}_r$ vanishes in the AHSS for $KO^*(\mathbb CG(\boldsymbol{\nu})(\omega))$. Consequently, by Corollary~\ref{d*,-1=0 implies AHSS collapse}, the AHSS collapses at $E_3$-page, if $n $ is odd.

Now suppose that $n$ is even. Since $\mathcal N^{\boldsymbol{\nu}}_{\odd}>1$, at least one part of $\boldsymbol{\nu}$ is odd. After relabeling the entries in $\boldsymbol{\nu}$, we may assume that $n_1$ is odd. Then $n n_1=n_2+\cdots+n_\ell$ is also odd. Consider the natural projection
\[
\pi\colon
\mathbb CG(\boldsymbol{\nu})(\omega)
\longrightarrow \mathbb CG(n_1, n-n_1)(\omega)
,\quad \text{defined by}\quad  \oplus_{i=1}^\ell V_i\mapsto V_1\bigoplus(\oplus_{i=2}^\ell V_i).
\]
Let $ \vartheta_{\mathcal N+1}$ denote its exceptional
generator of degree $2n-2$ in $H^*(\mathbb CG(\boldsymbol{\nu})(\omega);\sq)$ as in Theorem~\ref{Thm sq cohom of partial flag bundle} and $\vartheta$ denote the degree $2n-2$ exceptional generator in $H^*(\mathbb CG(n_1, n-n_1)(\omega))$.  By Proposition \ref{AHSS collapse for associated Grassmannian bundle of w+l}, $\vartheta$ is a permanent cycle in AHSS for $KO$-theory of $\mathbb CG(n_1, n-n_1)(\omega)$. Furthermore, we have $\pi^*( \vartheta)=\vartheta_{\mathcal N+1}.$
Consequently, $d_r^{*,-1}(\vartheta_{\mathcal N+1})=0$ in the AHSS for $KO^*(\mathbb CG(\boldsymbol{\nu})(\omega))$, using Leibniz rule.

Therefore, the AHSS for
$KO^*(\mathbb CG(\boldsymbol{\nu})(\omega))$ collapses at the
$E_3$-page.
\end{proof}
\begin{remark}\label{relaxing assumption}
    The assumption that the base space $B$ is $\sq$-even in
    Theorem~\ref{AHSS collapse for associated partial flag of w+l} is needed only when $\mathcal N^{\boldsymbol{\nu}}_\odd>1$ and $n$ is even, in order to apply Proposition~\ref{AHSS collapse for associated Grassmannian bundle of w+l}.
\end{remark}

\subsection{$KO$-theory of $\mathbb{H}G(\boldsymbol{\nu})(\omega)$}

As an immediate consequence of the study in complex case, we obtain the following result concerning the AHSS for the $KO$-theory of quaternionic partial flag bundles.

\begin{proposition}\label{AHSS collapse for quaternionic partial flag bundles}
Let $\omega$ be a quaternionic vector bundle over a $\sq$-even space $B$. Then the AHSS for the $KO$-theory of $\mathbb{H}G(\boldsymbol{\nu})(\omega)$ collapses at the $E_3$-page. Consequently, the $KO$-groups of $\mathbb{H}G(\boldsymbol{\nu})(\omega)$ are determined.
\end{proposition}

\begin{proof}
     By Theorem~\ref{Leray Hirsch for sq2 cohom}, one observes that the $\sq$-cohomology of $\mathbb HG(\boldsymbol{\nu})(\omega)$ concentrated in $4i$-degrees. Using Remark~\ref{collapse of sq point space}, one shows that the AHSS collapses at $E_3$-page. Finally, Remark~\ref{AHSS collapse implies KO groups} completes the proof.
\end{proof}

Applying Proposition~\ref{AHSS collapse for quaternionic partial flag bundles} iteratively along a tower $\mathcal T_{\mathbb H}$ of associated quaternionic partial flag bundles starting from  a quaternionic vector bundle over a finite CW complex whose cells are in $4i$-degrees (or, the $\mathbb Z/2$-cohomology concentrated in $4i$-degrees), one can show that the AHSS for $KO$-theory of $\mathcal T_{\mathbb H}$ collapses at $E_3$-page. Consequently, the $KO$-groups are understood completely.

\subsection{$KO$-theory of towers of associated partial flag bundles}

\begin{theorem}\label{ko of towers}
    Let $\mathcal{T}$ be a tower of associated partial flag bundles $\mathcal{T}_i := \mathbb{C}G(\boldsymbol{\nu}_i)(\eta_{i-1})$ for $i=1,\ldots,t$, where $\eta_i$ is a complex vector bundle over $\mathcal{T}_{i}$ and $\mathcal{T}_0=B$ is a $\sq$-even space. Assume  that the pairs $(\boldsymbol{\nu}_i, \eta_{i-1}), i=1, \ldots, t,$ satisfy $(1)$ or $(2)$.
    \begin{enumerate}
        \item The number $\mathcal{N}^{\boldsymbol{\nu}_i}_{\odd}$ of odd entries in $\boldsymbol{\nu}_i$ is at most $1$.
        \item The bundle $\eta_i$ has odd rank and admits a trivial summand of rank $\mathcal{N}^{\boldsymbol{\nu}_i}_{\odd}-1$.
    \end{enumerate}
    Then the AHSS for $KO^*(\mathcal{T})$ collapses at the $E_3$-page. Consequently, by Remark~\ref{AHSS collapse implies KO groups} and Theorem~\ref{Thm sq cohom of partial flag bundle}, the $KO$-groups of $\mathcal{T}$ are determined.
\end{theorem}
\begin{proof}
    Under assumption~(1), the result follows by applying Proposition~\ref{AHSS for CG(nu)(omega) with at most one odd in nu} iteratively along the tower. For assumption~(2), it follows from Theorem~\ref{AHSS collapse for associated partial flag of w+l} and Remark~\ref{relaxing assumption}.
\end{proof}

\begin{example}
The theorem above applies to the following classes of towers.
\begin{enumerate}
    \item The complex partial flag manifolds $\mathbb CG(\boldsymbol{\nu})$ with the number of odd entries $\mathcal N^{\boldsymbol{\nu}}_\odd\le 1$, or $n=\sum_i n_i$ odd, are immediate examples. 
    \item \emph{Certain generalized Bott towers.} Let $\mathcal{T}_i=\mathbb{P}(\varepsilon_{\mathbb{C}}\oplus\zeta_{i,1}\oplus\cdots\oplus\zeta_{i,n_i})$, where the $\zeta_{i,j}$ are line bundles over $\mathcal{T}_{i-1}$. In this case, $\boldsymbol{\nu}_i=(1,n_i)$, and thus $\mathcal{N}^{\boldsymbol{\nu}_i}_{\odd}=1$ whenever $n_i$ is even. Consequently, any generalized Bott tower for which all the $n_i$ are even satisfies condition~(1), irrespective of the choice of the line bundles $\zeta_{i,j}$. A study of $KO$-theory on Bott towers (more generally, toric manifolds) can be found in \cite{BB}.
    \item \emph{Certain generalized Milnor manifolds.}
    Let $\xi_2$ be the canonical complex vector bundle of rank $m$ over the projective space $\mathbb{C}G(1,m)$. For $m\le n$, the projectivization $\mathbb{C}G(1,n-1)(\xi_2\oplus\varepsilon_{\mathbb{C}}^{n-m})$ is the Milnor hypersurface $H(m,n)$. It is a two-stage tower with $B=\{*\}$, $\boldsymbol{\nu}_1=(1,m)$ and $\boldsymbol{\nu}_2=(1,n-1)$. Hence condition~(1) holds at both stages when $m$ is even and $n$ is odd. The $KO$-groups of arbitrary Milnor hypersurfaces are computed in \cite{SST}. 

    Generalized Milnor manifolds (GMMs) were introduced and studied in
\cite{BMS} as generalizations of Milnor hypersurfaces. They are defined
as follows. Let $0<n_1\le n_2\le\cdots\le n_t$ be a sequence of
integers. Set $H_0=\{*\}$ and
$\eta_0=\varepsilon_{\mathbb C}^{n_1+1}$. For
$i=1,\ldots,t$, let
\[
H_i:=\mathbb{C}G(1,\operatorname{rank}(\eta_{i-1})-1)
(\eta_{i-1})
\]
be the projectivization of $\eta_{i-1}$, with projection
$p_i\colon H_i\to H_{i-1}$. Let
$\xi_i\subset p_i^*\eta_{i-1}$ denote the canonical line bundle
over $H_i$, and let $\xi_i^\perp$ be its orthogonal complement.
For $i=1,\ldots,t-1$, set
\[
\eta_i:=\xi_i^\perp\oplus
\varepsilon_{\mathbb C}^{\,n_{i+1}-n_i}.
\]
The resulting space $H_t$ is called a generalized Milnor manifold.
Note that, for each $i=1,\ldots,t$, $\operatorname{rank}(\eta_{i-1})=n_i-i+2,$
and hence the fibre of $p_i$ is
$\mathbb{C}P^{n_i-i+1}$. Thus, $H_t$ is a tower of associated
partial flag bundles
\[
\mathcal T_i=H_i=
\mathbb{C}G(\boldsymbol{\nu}_i)(\eta_{i-1}),
\]
where $\boldsymbol{\nu}_i=(1,n_i-i+1)$. In particular, for
$t=2$, taking $n_1=m$ and $n_2=n$, we recover the Milnor
hypersurface $H(m,n)$. Consequently, every generalized Milnor
manifold for which the fibres at all stages have even complex
dimension satisfies condition (1) in
Theorem~\ref{ko of towers}.
\end{enumerate}
\end{example}

\subsection*{Declaration on the use of AI}

During the preparation of this article, large language models (LLMs) were used to polish the language, improve readability, format \LaTeX{} code, and assist with understanding existing literature. ChatGPT is used to locate Proposition~\ref{filtered regular sequence} in \cite{NO}  and to provide assistance in developing the proof of Lemma~\ref{regularity and torsion free} based on that proposition. All other mathematical ideas, results, and proofs are human-produced. The authors carefully checked the text after each round of polishing and take full responsibility for the content of the article.

\end{document}